\documentclass[11pt,reqno]{amsart}
\usepackage[letterpaper,left=30mm,right=30mm,top=27mm,bottom=28mm,includehead,includefoot,headheight=14pt,headsep=17pt]{geometry}
\usepackage[T1]{fontenc}
\usepackage{lmodern}
\usepackage{amsmath,amssymb}
\usepackage[unicode,hidelinks,bookmarksnumbered,bookmarksdepth=2]{hyperref}
\usepackage{microtype}
\allowdisplaybreaks[1]
\hypersetup{pdftitle={Mixing of ring class packets on quaternionic quotients},
 pdfauthor={Kwang-Seob Kim},pdfsubject={Equidistribution of pairs of CM points}}
\newtheorem{theorem}{Theorem}
\newtheorem{proposition}{Proposition}[section]
\newtheorem{lemma}[proposition]{Lemma}
\newtheorem{corollary}[proposition]{Corollary}
\theoremstyle{definition}
\newtheorem{example}[proposition]{Example}
\newcommand{\Q}{\mathbb Q}
\newcommand{\R}{\mathbb R}
\newcommand{\Z}{\mathbb Z}
\newcommand{\A}{\mathbb A}
\newcommand{\C}{\mathbb C}
\newcommand{\OO}{\mathcal O}
\newcommand{\av}{\mathbb E}
\DeclareMathOperator{\Cl}{Cl}
\newcommand{\NN}{\operatorname{N}}
\newcommand{\nr}{\operatorname{nrd}}
\newcommand{\Ad}{\operatorname{Ad}}
\newcommand{\Kt}{K_\infty}
\newcommand{\tr}{\operatorname{tr}}
\newcommand{\Mat}{\operatorname{Mat}}
\newcommand{\DetF}{\mathcal F}
\newcommand{\pair}[2]{\langle #1,#2\rangle}
\newcommand{\Pic}{\operatorname{Pic}}
\newcommand{\cR}{\mathcal R}
\newcommand{\HH}{\mathcal H}
\newcommand{\XX}{\mathbb X}
\newcommand{\disc}{\operatorname{disc}}
\newcommand{\vol}{\operatorname{vol}}
\newcommand{\sm}[4]{\left(\begin{smallmatrix}#1&#2\\#3&#4\end{smallmatrix}\right)}
\newcommand{\End}{\operatorname{End}}
\title[Mixing of ring class packets]{Mixing of ring class packets\\ on quaternionic quotients}
\author{Kwang-Seob Kim}
\address{Department of Mathematics, Chosun University, Gwangju, Republic of Korea}
\date{}
\begin{document}
\begin{abstract}
We prove the mixing conjecture of Michel and Venkatesh for CM points
on the modular surface and extend it to imaginary quadratic orders
of arbitrary conductor. Let $s$ be an invertible ideal class of such
an order. As the least norm of an integral ideal representing $s$
tends to infinity, a uniformly chosen CM point of the order and its
translate by $s$ become equidistributed with respect to the product
of two copies of hyperbolic probability measure. Both the field and
the conductor may vary. For definite and indefinite quaternionic
quotients, the comparison measure is a mixture of product measures
whose weights are given by the joint distribution of the two reduced
norm classes. We average simultaneous translations at split primes,
choosing each prime by a signed Hecke estimate for a family of
moments of increasing order. To pass from Haar measure to the CM
packet, we count pairs of embeddings of a positive binary lattice
into a lattice in a quaternion algebra equipped with a scaled
reduced norm.
\end{abstract}
\maketitle
\tableofcontents
\section{Introduction}
Fix an imaginary quadratic order. Choose a CM point uniformly from
its packet on the modular surface and translate it by a prescribed
ideal class.
Each coordinate of the resulting pair is uniform on the same finite
set. How much does the first point tell us about the second?

For the identity class the pair lies on the diagonal. More generally,
an integral invertible ideal of norm $a$ gives an isogeny of degree
$a$. A bound on the least such $a$ confines the pair to a fixed finite
union of Hecke correspondences. Michel and Venkatesh
\cite[Conjecture 2]{MVL} asked whether, for maximal orders, escape
from these correspondences suffices for independence in the limit.
The requirement that the class be prescribed is essential to the
question. Averaging over all classes gives the product of the two
packet measures exactly, by the group law.

Write $\cR=\Z+f\OO_E$ for the order of conductor $f$ in an imaginary
quadratic field $E$. Put $H=\Pic(\cR)$, $h=|H|$, $D_0=|\disc E|$,
$D=D_0f^2$ and, for $s\in H$,
\[
 A=a_f(s)=\min_{\substack{\mathfrak a\subseteq\cR\ \mathrm{invertible}\\
                        [\mathfrak a]=s}}[\cR:\mathfrak a].
\]
Under a fixed complex embedding, a proper invertible ideal of class $t$
defines a lattice up to homothety, hence a point $z_t$ of
$Y(1)=\mathrm{PSL}_2(\Z)\backslash\mathbb H$. Let $\mu_1$ be hyperbolic probability.
\begin{theorem}\label{th:mod}
If $D\to\infty$ and $A\to\infty$, then
\[
 h^{-1}\sum_{t\in H}\delta_{(z_t,z_{ts})}\longrightarrow\mu_1\otimes\mu_1
\]
weakly. Both $E$ and $f$ may vary.
\end{theorem}
The assertion includes shifts for which $A$ grows more slowly than
every positive power of $\log D$. In terms of compactly supported
continuous functions $F_1,F_2$ on $Y(1)$, it says that
\[
 \frac1h\sum_{t\in H}F_1(z_t)F_2(z_{ts})
   -\left(\int F_1\,d\mu_1\right)\left(\int F_2\,d\mu_1\right)
 \longrightarrow 0.
\]
In this sum we keep the shift $s$ fixed as $t$ runs through $H$.
The choice of $s$ may vary along the sequence.

The proof uses a supply of primes which split in $E$. We let the
primes vary with the packet. When $E$ varies we obtain them from
the zero-free half-plane for Dirichlet $L$-functions in \cite{Z}
(Lemma~\ref{lem:split}). For a fixed $E$ the prime number theorem
in arithmetic progressions suffices. We use no Ramanujan assumption
for Maass forms.

\subsection*{The quaternionic statement}
Let $B$ be a quaternion algebra over $\Q$, including $\Mat_2(\Q)$, with
finite discriminant $d_B$ and a maximal order $\OO$. Write $\nr$ for
reduced norm, $G=PB^\times$, $K$ for the image of $\widehat\OO^\times$
in $G(\A_f)$ and $\Kt$ for a maximal compact torus of $G(\R)$. In the indefinite
case fix $B_\infty\simeq\Mat_2(\R)$ carrying $\Kt$ to
$\mathrm{PSO}(2)$, by real conjugacy. Fix an open subgroup
$U\subseteq K$. Use probability measures induced by Haar measure on
\[
 \XX=G(\Q)\backslash G(\A),\qquad
 Y_U=\XX/(U\Kt),\qquad Y=Y_K.
\]
The measure on $\XX$ is $\mu$ and its pushforward is $\mu_U$.
Write $[x]_U$ for projection. For an embedding $E\hookrightarrow B$ let
$T=E^\times/\mathbb G_m$ denote the projective torus and choose $g$ with
\[
 E\cap g_f\widehat\OO g_f^{-1}=\cR,\qquad
 g_\infty^{-1}T(\R)g_\infty=\Kt.
\]
The order in this condition is measured at maximal level, even when
the points will be observed at level $U$. At $p\mid d_B$, the local
algebra is division, so $E_p$ is a field. The unique maximal order
consists of the elements of nonnegative valuation. Its intersection
with $E_p$ is $\OO_{E,p}$ for every conjugate of the embedding.
Consequently $(f,d_B)=1$ is forced by optimality. There is no such
restriction for $B=\Mat_2(\Q)$.
For a finite torus element $s$ use its image at
maximal level in $H$ to define $A$. The measure $\nu_s^U$ is the image of
Haar probability $dt^1$ on $[T]=T(\Q)\backslash T(\A)$ under
\[
 t\longmapsto ([tg]_U,[tsg]_U).
\]
We suppress the index $U$ when testing against lifted functions.

There is a finite obstruction at some levels. Put
\[
 \mathcal D_U=\A_f^\times/
       \big(\Q_{>0}^\times\A_f^{\times 2}\nr(\widetilde U)\big)
\]
where $\widetilde U$ is the inverse image in $\widehat\OO^\times$.
The map $c_U$ to this group is the finite reduced norm of a representative
with positive real norm. Such representatives exist by the reduced norm
theorem. Two choices differ in norm by a positive rational, a square and
a unit norm from $\widetilde U$. Write $\mu_{U,a}$ for Haar probability
conditioned on $c_U=a$. All classes have equal mass by right invariance
on $\XX$ and local surjectivity of reduced norm.
\begin{theorem}\label{th:main}
Let $\omega_s=(c_U\times c_U)_*\nu_s^U$ be the joint distribution on
$\mathcal D_U^2$. For fixed $B,U$ as above, if $D,A\to\infty$, then
\[
 \nu_s^U-\sum_{a,b\in\mathcal D_U}\omega_s(a,b)
        \,\mu_{U,a}\otimes\mu_{U,b}\longrightarrow0
\]
against bounded continuous functions on $Y_U^2$. In particular if $\mathcal D_U=1$,
the limit is $\mu_U\otimes\mu_U$.
\end{theorem}
The comparison measure may vary along the sequence. For example, if
the first norm class is $a$, the second must be $a\,c_U(s)$. On any
subsequence on which $\omega_s$ converges, the theorem gives the limit
by replacing $\omega_s$ with its limit in the finite sum. We use no
equidistribution assertion for the distribution on this finite group.

For indefinite $B$, strong approximation for $\mathrm{SL}_1(B)$ identifies
these classes with the connected components. Indeed, after adjusting by
a rational element, central scalars and level units, the quotient of
two representatives of the same norm class can be made to have norm
one at finite places. Strong approximation moves its finite part into
the prescribed open subgroup. The remaining real positive component
is connected. For definite $B$ the norm partition need not separate
the topological components. At $U=K$ the norm class group is trivial in
both cases since local maximal order units realize all unit norms.
For the split group at this level, the usual lattice uniformization
gives Theorem~\ref{th:mod}. Represent $E$ by multiplication on a rational
basis and take the lattice of $\cR$ at finite places, with the complex
structure of the chosen embedding at infinity. Multiplying the local
lattices by $t$ gives $E\cap t\widehat\cR$. The opposite convention
replaces $t,s$ by $t^{-1},s^{-1}$, preserving the minimum by conjugation.

\subsection*{Why the level matters}
For any character $\xi$ of $\mathcal D_U$ one has the exact identity
\[
 \xi(c_U(tg))\xi(c_U(tsg))=\xi(c_U(s)).
\]
To evaluate $c_U$ on a group element, we use its image in $Y_U$.
On $G(\A)$ the resulting map is a homomorphism. Indeed, writing
$\delta(x)\in\{\pm1\}$ for the sign of the real reduced norm of a
lift, its value is the class of $\delta(x)\nr(x_f)$. Changing to a
representative of positive real norm multiplies the finite norm
by a rational of sign $\delta(x)$, which gives exactly this class. The group $\mathcal D_U$ has exponent two. Thus the
left hand side equals $\xi(c_U(tg))^2\xi(c_U(s))=\xi(c_U(s))$.
If $\xi\ne1$, uniformity on the norm classes gives
\[
  \int_{Y_U^2} \xi(c_U(x))\,\xi(c_U(y))\,d\mu_U(x)d\mu_U(y)
  =\left(\frac1{|\mathcal D_U|}\sum_{a\in\mathcal D_U}\xi(a)\right)^2=0.
\]
The packet integral, on the other hand, has absolute value one. For example take $B=\Mat_2(\Q)$ and let $U$ impose
square determinant modulo five and no other restriction. This gives
a nontrivial character. Indeed write an id\`ele as $ru$ with
$r\in\Q_{>0}^\times$ and $u\in\widehat\Z^\times$. The factorization is
unique, since $r$ is determined by its valuations. The Legendre symbol
$(u_5/5)$ is trivial on squares and on the determinants of
$\widetilde U$ and takes the value $-1$ on a unit with nonsquare
reduction at five. Take $E=\Q(i)$ and $f=3^k$, with the lattice data just described.
The class numbers tend to infinity, and for fixed $R$ the number of
integral ideals of index at most $R$ is bounded by the number of such
sublattices of $\Z^2$, independently of $k$. Thus shifts with $A\to\infty$
exist. Unrestricted product convergence fails even if tested only on
compactly supported functions, since vague convergence of probability
measures to a probability measure implies weak convergence.
This example concerns the formulation for general level in
\cite[Sections 3.2 and 4.4, Conjecture 2]{BBK}. The level in
\cite[Theorem 4.2]{BBK} has trivial norm class group, as does the
modular surface of Theorem~\ref{th:mod}.

\subsection*{Previous work}
Khayutin \cite{K} established mixing on the indefinite side for
fundamental discriminants subject to splitting at two fixed primes
and a condition on exceptional zeros. The proof uses rigidity of
joinings and a separate estimate to control concentration near Hecke
correspondences. Blomer, Brumley and Khayutin \cite[Theorem 4.2]{BBK}
proved effective estimates at maximal level for fundamental
discriminants under GRH, with Ramanujan also assumed in the indefinite
case. Their theorem for the modular surface concerns the discrete
spectrum. The conclusion here is qualitative and includes the
continuous spectrum.

For the equal-speed joint Linnik problem, Blomer, Brumley and
Radziwi\l\l{} \cite[Theorem 2.5]{BBR} take the two quaternion algebras
to be nonisomorphic. On the self-product considered here one must
also control the relative position of the two points in their
common packet. The minimum $A$ measures this position.

Our count of pairs of embeddings builds on Kim, Wieser and Yang
\cite[Sections 5--6]{KWY}. In their work on primitive representations
of binary forms by quaternary forms they study the matrix of cross
pairings, treat nonfundamental discriminants and introduce a tangent
lattice to exploit a square condition. They discuss the bearing of
their method on mixing in \cite[Remark 1.4]{KWY}. Here the modulus
comes from a growing set of split primes chosen using the test
functions. The count must be uniform in that choice. We work with
lattices attached to maximal orders in both signatures and include
pairs whose images span only three dimensions. In signature $(2,2)$
two distinct vectors of the same positive norm can have isotropic
difference. We treat this case separately in Section~\ref{sec:count}.

\subsection*{How the two estimates fit together}
Subtract the mean of each test on each norm class. For the resulting
functions we seek cancellation in the joint period. The treatment
of a short shift uses a single CM orbit. An ideal of norm $A$ realizes
the second coordinate as a Hecke translate of the first. Their product
is a test of level polynomial in $A$, and Section~\ref{sec:period}
bounds its period by
\[
 O_{B,U,F,\epsilon}\big(A^{-1/4+\epsilon}+A^{C_1}D^{-c_0}\big).
\]
The first term bounds the character part of the product by decay of
matrix coefficients. The second bounds the remaining torus period,
including the contribution from primes dividing the order conductor.
Together they suffice for $A\le D^{\delta_0}$ with $\delta_0>0$ fixed
and sufficiently small.

For larger $A$ we use the freedom to translate both coordinates by
the same torus element. This preserves the joint period exactly. At
each of $r$ split primes there are two opposite translations, giving
an average $C_r$ of $2^r$ products. To see how much cancellation
we need, consider the common level of these products. Its index in
each variable is $M^{1+o(1)}$, where
\[
 M=\prod_{i=1}^r p_i^2=D^{1/2-\alpha+o(1)}.
\]
We choose $\alpha>0$ in Section~\ref{sec:split}. Thus the index lies
just below the scale of the class number $h=D^{1/2+o(1)}$.

The difficulty is that $2^r=M^{o(1)}$. Even the diagonal contribution
to a second moment bound is on the scale $2^{-r}$. We need a bound
on the much smaller scale $M^{-1+\epsilon}$ for the Haar measure of
the set where $|C_r|$ exceeds a fixed threshold. Proposition~\ref{prop:haar}
gives, for $\tau,\epsilon>0$,
\[
 \mu^2\{|C_r|>\tau\}\ll_{F,\tau,\epsilon} M^{-1+\epsilon}.
\]
The proof uses high moments. At the level determined by the first
$j$ primes, a Rankin--Selberg estimate for the symmetric square
bounds every signed average of the remaining Hecke operators
(Lemma~\ref{lem:signed}). For each term in the moment recurrence
we choose signs that give its absolute value. We can then choose
one prime that controls all the terms, for both tests, before moving
to the next level.

A bound for Haar measure alone says little about a finite packet.
Over a fixed compact subset of the coarse quotient, label each pair
of points by its two finite cosets at the new level. A label at which
$|C_r|>\tau$ accounts for a neighborhood of volume
$\gg M^{-2+o(1)}$ at threshold $\tau/2$. Only boundedly many of
these neighborhoods overlap. Hence at most $O(M^{1+\epsilon+o(1)})$
labels can occur in the exceptional set.

Let $\rho(c)$ be the number of retained indices with label $c$,
divided by $h$. The sum of the squares of these proportions counts, after division by
$h^2$, pairs of indices with the same label. For such a pair the
cross pairings of two binary lattices satisfy a congruence modulo
$p_i^2$ at every selected prime. Sections~\ref{sec:gram}--\ref{sec:end}
use these congruences to prove
\[
 \sum_c\rho(c)^2\ll D^{-1/2+o(1)}
\]
for \emph{every} admissible list of primes. We may therefore use the
list chosen by the moment argument. If $\mathcal B$ is the set of
exceptional labels, Cauchy--Schwarz now gives
\[
 \sum_{c\in\mathcal B}\rho(c)
 \le (\#\mathcal B)^{1/2}\Big(\sum_c\rho(c)^2\Big)^{1/2}
 \ll M^{(1+\epsilon)/2+o(1)}D^{-1/4+o(1)}=o(1)
\]
for sufficiently small $\epsilon$. This is where the margin
$M<D^{1/2}$ enters. Equidistribution of the marginals controls
the discarded part at the cusp. Restoring the norm class means
gives the finite sum in Theorem~\ref{th:main}.

\section{Preliminaries}\label{sec:prelim}
\subsection{The packet and its measure}
Write $\A$ and $\A_f$ for the ad\`eles and finite ad\`eles of $\Q$. For a lattice $L$ we
use $\widehat L=L\otimes\widehat\Z$ and $L_p=L\otimes\Z_p$. A finite id\`ele $t$ of $E$
determines the invertible ideal $E\cap t\widehat\cR$. Local generators give the
inverse construction. Passing to classes and using
$\A_f^\times=\Q^\times\widehat\Z^\times$ gives
\[
 H=E^\times\backslash\widehat E^\times/\widehat{\cR}^{\,\times}
  \simeq T(\Q)\backslash T(\A)/(T(\R)\,\overline{\widehat{\cR}^{\,\times}}).
\]
The bar denotes the image in $T(\A_f)$. Localizing optimality and then applying it to
an element and its inverse gives
\[
 E_p\cap g_p\OO_pg_p^{-1}=\cR_p,\qquad
 E_p^\times\cap g_p\OO_p^\times g_p^{-1}=\cR_p^\times .
\]
Thus the map $t\mapsto[tg]_K$ is well defined on $H$. The probability measure on
$[T]=T(\Q)\backslash T(\A)$ pushes forward to counting measure divided by $h$ on the
displayed finite quotient. We always count indices, even when their images coincide.

Concretely, replacing $t$ by $etu$ with $e\in E^\times$ and
$u\in\widehat{\cR}^{\,\times}$ changes $tg$ by $e$ on the left and
$g_f^{-1}ug_f\in K$ on the right, with the real factor of $e$ absorbed
by $\Kt$. The same computation applies to $ts$ since $u$ commutes with $s$.
\subsection*{Size of the packet}
For the dependence on the conductor, the local calculation behind the class
number formula is useful. At $p^a\Vert f$ the units of $\cR_p$ reduce to
the scalar units modulo $p^a\OO_{E,p}$. The ratio of the unit counts is
\[
 \frac{|(\OO_{E,p}/p^a\OO_{E,p})^\times|}
      {|(\Z/p^a\Z)^\times|}
 =p^{a-1}
 \begin{cases}
 p-1 &\text{if $p$ splits},\\
 p+1 &\text{if $p$ is inert},\\
 p   &\text{if $p$ ramifies}.
 \end{cases}
\]
Indeed modulo $p$ the numerator is respectively $(p-1)^2,p^2-1,p(p-1)$,
by the product, field and dual number descriptions. Each subsequent lift
multiplies the numerator by $p^2$ and the denominator by $p$.
Replacing $\widehat{\cR}^{\,\times}$ by $\widehat\OO_E^\times$ in the
class quotient gives $\Cl(E)$. In the kernel the product of these local
indices must be divided by the index of the global units, since
$E^\times\cap\widehat\OO_E^\times=\OO_E^\times$.
Let $\chi=\chi_{-D_0}$ be the primitive quadratic character of $E$, and
$h_E=|\Cl(E)|$. The ring class number formula gives
\[
 h=\frac{h_E f}{[\OO_E^\times:\cR^\times]}
   \prod_{p\mid f}(1-\chi(p)/p)=D^{1/2+o(1)} .
\]
Indeed the unit index is bounded, the product and its reciprocal are
$O_\epsilon(f^\epsilon)$, and the class number formula and Siegel's bound give
$h_E=D_0^{1/2+o(1)}$ when $D_0$ grows. For bounded $D_0$ the field factor is bounded
above and below. Throughout, a factor $D^{o(1)}$ in an upper bound may be replaced by
$O_\epsilon(D^\epsilon)$ for each $\epsilon>0$. In equalities we use the
corresponding two-sided convention. We allow constants to depend on $B$ and write $F$
for the fixed test functions in subscripts.

\subsection{The binary form of a shift}
Choose a finite id\`ele lifting the torus element $s$. We also denote
this lift by $s$. Until Section~\ref{sec:spectral} and again in
Section~\ref{sec:gram}, $N$ denotes an ideal norm. Set $I=E\cap s^{-1}\widehat\cR$, let $N=\NN(I)$
be its covolume relative to $\cR$, and put
\[
 q(v)=\NN_{E/\Q}(v)/N \qquad(v\in I).
\]
The local calculation works also at primes dividing $f$.
Multiplication by $s_p$ identifies $I_p=s_p^{-1}\cR_p$ with
$\cR_p$. In these coordinates
\[
 v_p(N)=-v_p(\NN_{E_p/\Q_p}s_p),\qquad
 q(s_p^{-1}u)=\frac{\NN_{E_p/\Q_p}(u)}
                         {N\NN_{E_p/\Q_p}(s_p)}\quad(u\in\cR_p).
\]
The denominator is a $p$-adic unit. Hence $q$ is integral, and
$u=1$ gives a unit value at every prime. A common prime divisor
of the three coefficients in an integral basis would divide every
value over $\Z_p$, so $q$ is primitive.

For the discriminant, let $S_{\cR}$ be the Gram matrix of the norm
on a basis of $\cR$ and let the columns of $P_I$ give a basis of
$I$ in these coordinates. Since $|\det P_I|=N$, the Gram matrix
$S_I$ of $q$ satisfies
\[
 S_I=N^{-1}P_I^t S_{\cR} P_I,\qquad
 \det S_I=N^{-2}(\det P_I)^2\det S_{\cR}=\det S_{\cR}.
\]
Thus $\disc(q)=-4\det S_{\cR}=-D$.

For $0\ne v\in I$ the ideal $(v)I^{-1}$ is integral, invertible, of class $s$ and
norm $q(v)$. Conversely, if $\mathfrak a$ is integral and invertible
with $[\mathfrak a]=s$, the ideal $\mathfrak a I$ is principal.
Writing $\mathfrak a I=(v)$ gives $v\in I$ since
$\mathfrak a I\subseteq I$, and $\mathfrak a=(v)I^{-1}$. In particular
$\min q=A$. A shortest vector is primitive, as division by any common
factor of its coordinates would shorten it. Complete it to a basis.
Replacing the second vector by itself plus $k$ times the first
changes the middle coefficient by $2kA$. We can therefore arrange
that its absolute value is at most $A$. Minimality bounds the last
coefficient from below by $A$. In this basis we write
\[
 q(u,v)=Au^2+B_0uv+Cv^2,\qquad |B_0|\le A\le C,\qquad
 4AC-B_0^2=D .
\]
The reduction inequalities give
\[
 3AC\le4AC-A^2\le D\le4AC,\qquad A^2\le AC .
\]
In particular $A\le\sqrt{D/3}$ and $AC\asymp D$. We shall use
the shortest vector to treat short shifts and the whole lattice
$I$ to count pairs of embeddings in Section~\ref{sec:gram}. The
bounds above determine the side lengths of the counting box and
bound the cost of excluding primes dividing $A$.
\subsection{Hecke correspondences and the single period}
Write $\nr$ for the reduced norm on $B$. Choose $v_1\in I$ with $q(v_1)=A$. A
shortest vector is primitive, so $v_1\notin pI_p$ for every $p$. Extend $s$ by
$s_\infty=1$ and take $b=g^{-1}v_1sg$. Then $b_\infty\in\Kt$. With the indicated lift
at each finite place we have
\[
 b_p\in\OO_p\setminus p\OO_p,\qquad
 v_p(\nr b_p)=v_p(A).
\]
For the lift $b_p=g_p^{-1}v_1s_pg_p$, the equality of valuations follows
from $q(v_1)=A$ and $v_p(N)=-v_p(\NN_{E_p/\Q_p}s_p)$. Since
$v_1s_p\in\cR_p$, optimality gives $b_p\in\OO_p$.
If it belonged to $p\OO_p$, optimality applied to $v_1s_p/p$ would give
$v_1\in pI_p$. Thus at a split place of $B$ the smaller elementary divisor
exponent is zero. The sum of the two exponents is the valuation of the
determinant, which is $v_p(A)$. At a division place $p\OO_p$ is the square of the
maximal ideal, so $v_p(A)\le1$.

For $p\nmid d_B$ identify $\OO_p$ with $\Mat_2(\Z_p)$. The Cartan distance of $x\in
G(\Q_p)$ is the difference of the exponents of its elementary divisors. Equivalently
$x\in K_pa_\ell K_p$ with $a_\ell=\operatorname{diag}(p^\ell,1)$ and $\ell$ equal to
that distance. Here $K_p$ is the local factor of $K$. Thus for bounded $A$ only
finitely many double cosets $Kb_fK$ occur. Each is a finite union of right cosets,
defining a finite correspondence on $Y$. For each fixed first
coordinate the fiber of such a correspondence in the second coordinate
is finite. The measure $\mu_K$ has no atoms, so Fubini gives product
measure zero. Each correspondence is closed, since the map to the
first factor from the common finite cover is proper. Thus a subsequence
with bounded $A$ cannot converge to product Haar probability. This is
the obstruction described at the beginning.

For a function on $Y_U$ use the same letter for its lift to $\XX$ and put
$R(a)F(x)=F(xa)$. Denote Haar probability on $[T]$ by $dt^1$. Define
\[
 W=F_1\,R(b)F_2,\qquad
 \nu(V)=\int_{[T]}V(tg)\,dt^1.
\]
Since $tgb=v_1tsg$ and $v_1$ is rational, $W(tg)=F_1(tg)F_2(tsg)$. Integration over $[T]$ gives
\[
 \nu_s(F_1\otimes F_2)=\nu(W).
\]

\subsection{Spectral conventions}\label{sec:spectral}
Use real smooth tests fixed on the right by $U\Kt$, equal outside a compact
subset of $Y_U$ to a function of $c_U$. This class contains $C_c^\infty$
and is stable under subtraction of conditional means over the norm classes.
Since $b_\infty\in\Kt$ we use the
finite part of $b$ alone in $R(b)$ from now on. This ensures that finite
translation commutes with real differentiation.

Let $K_p(p^j)$ be the projective image of the principal congruence
subgroup at a split place of $B$, and $K_p(1)=K_p$. For $j>0$,
\[
 [K_p:K_p(p^j)]=p^{3j}(1-p^{-2}).
\]
This follows by dividing the order of $\mathrm{GL}_2(\Z/p^j\Z)$ by
the number of scalar units. Fix a positive integer $N_*$ and normal
open subgroups at the division places so that the associated product
of principal subgroups and these fixed subgroups lies in $U$. At
division places take subgroups normal in the entire local group,
which is compact. We allow enlargement of $N_*$ at fixed places.
The product $W$ is fixed by $U\cap bUb^{-1}$, which contains principal
level $N=N_* A$ with these same division factors. Indeed at $p\nmid d_B$
conjugation by $\operatorname{diag}(p^j,1)$ costs at most $j=v_p(A)$
powers of $p$ in either direction. More explicitly, if
$a_j=\operatorname{diag}(p^j,1)$, $i=v_p(N_*)$ and $H=(h_{kl})$
is integral, then
\[
 a_j^{-1}(1_2+p^{i+j}H)a_j
 =1_2+
 \begin{pmatrix}p^{i+j}h_{11}&p^i h_{12}\\
                 p^{i+2j}h_{21}&p^{i+j}h_{22}\end{pmatrix}.
\]
The determinant is unchanged. The right side belongs to the level
of exponent $i$ whenever the original matrix is invertible over
$\Z_p$. Conjugation in the other direction interchanges the
off-diagonal exponents. The two compact factors of the Cartan
decomposition preserve each principal subgroup by normality. At primes outside the fixed set where $U$ has full
factor $K_p$, this intersection contains a conjugate by $K_p$ of the
diagonal units, by the same Cartan decomposition.

We use the automorphic Plancherel decomposition with probability
normalization on $\XX$ (see \cite[Section 9]{BBK}, \cite[Section 2]{MV}).
The characters at level $U$ are precisely the functions $\xi\circ c_U$.
Indeed one-dimensional representations factor through the reduced
norm, the center imposes triviality on squares and the rational
norms give the stated quotient. Thus the projection onto characters is
conditional expectation over the norm classes. This also holds at
any smaller level, with its corresponding norm quotient.
All remaining discrete constituents transfer by Jacquet--Langlands
to unitary cuspidal representations $\pi$ of $\mathrm{GL}_2$ with
trivial central character. For the split algebra the other spectrum
consists of unitary Eisenstein families. We take compact-picture
orthonormal sections with the usual unitary-axis measure, as in
Section~\ref{sec:period}.

If $\lambda_\pi$ is the eigenvalue of the nonnegative real Laplacian
on the $\Kt$-fixed space, a cuspidal transfer at principal level $N$
satisfies
\[
 \mathcal C(\pi)\ll_{B,U} \big(N(2+\sqrt{\lambda_\pi})\big)^{O(1)}.
\]
At $p\nmid d_B$ the local conductor exponent is at most $2v_p(N)$ by
\cite[Theorem 1.2]{MY}. At division primes only finitely many local
types occur. At infinity the parameters have size $O(1+\sqrt{\lambda_\pi})$
by the spherical parametrization in the indefinite case or by the
weight of the discrete series transfer in the definite case.

We use the Kim--Sarnak bound $7/64$ \cite{KS} for the local exponents
of the cuspidal transfers. At a ramified finite place any complementary
series with trivial central character is a quadratic twist of an
unramified one. Extending the inverse unit character to a Dirichlet
character and twisting globally reduces the exponent bound to the
unramified case. At a split place and for principal level $p^j$
unit vectors $v,w$ we will use the weaker inequality
\[
 |\langle\pi_p(x)v,w\rangle|
 \le p^{3j}(1+\ell)p^{-\ell/4},
\]
where $\ell$ is the Cartan distance. Indeed the tensor square is
tempered. For a complementary series the fixed-vector coefficient
decay with exponent $1/3$
makes products of two coefficients belong to $L^{2+\epsilon}$,
since the shell volume is $O(p^\ell)$. In \cite[Section 2.5.1]{MV}
any exponent $1/2-\theta$ with $3/26<\theta<1/4$ suffices.
The same reasoning applies to tempered constituents. The products
span coefficients on a dense subspace, giving temperedness by the
matrix coefficient criterion \cite{CHH}. Apply the tempered estimate
of \cite[Section 2.5.1, footnote 15]{MV} to $v\otimes v,w\otimes w$.
Their orbits under the maximal compact group span spaces of dimension
at most $p^{3j}$, and $\Xi_p(x)\le(1+\ell)p^{-\ell/2}$.
Indeed the compact orbit of $v\otimes v$ is indexed by a
quotient of $K_p/K_p(p^j)$, even though the vector is in a tensor
product. Thus the coefficient bound gives
\[
 |\langle\pi_p(x)v,w\rangle|^2
 \le p^{3j}\Xi_p(x)\le p^{3j}(1+\ell)p^{-\ell/2}.
\]
Taking square roots and enlarging the prefactor gives the asserted
inequality. Unitary Eisenstein
data are tempered at the finite split places as well.

\subsection{Averages and conventions}
We use probability Haar measure for compact group averages. For a compact
subgroup $U$, the operator $P_U=\int_U R(u)\,du$ is an orthogonal
projection. On $U$-fixed functions the double coset average attached to $b$
is $P_UR(b)P_U$, since
\[
 (P_UR(b)P_UF)(x)=\int_{U\times U}F(xu_1bu_2)\,du_1du_2.
\]
This formula explains the normalizations of the Hecke operators below.
In the first application $b$ represents a short ideal. In the second it
is the quotient of two opposite translates. The distinction determines
the Cartan distance at which the spherical bound is evaluated.

The small powers suppressed in the estimates below can be handled uniformly
as follows. For fixed $C_1,C_2$ and $1\le n\le D^{C_1}$ we have
\[
 C_2^{\omega(n)}\prod_{p^a\Vert n}(a+1)^{C_2}=D^{o(1)}
 \quad(C_2\ge1).
\]
For any $\epsilon>0$ choose $p_0$ so large that
$C_2(a+1)^{C_2}\le p^{\epsilon a}$ for all $a\ge1$ and $p>p_0$.
For each smaller prime the ratio to $p^{\epsilon a}$ is bounded as $a$
varies. Multiplication gives $O_{\epsilon,C_2}(n^\epsilon)$.
Here $\omega(n)$ counts distinct prime factors.

\section{The period of a product}\label{sec:period}

Write $\Pi_{\rm char}$ for the orthogonal projection onto the automorphic
characters, including the constants. We first remove this whole space.
The distinction between projecting off the characters and subtracting
the mean will matter at a general finite level.

\begin{proposition}\label{prop:single}
For the product $W=F_1 R(b)F_2$ of Section~\ref{sec:prelim} there are
constants $C,c_0>0$ such that
\[
 \left|\nu(W-\Pi_{\rm char} W)\right|
       \ll_{B,U,F_1,F_2}(1+A)^C D^{-c_0}. \tag{1}\label{eq:1}
\]
For a single fixed test function the same estimate holds with $A=1$,
by taking the second function to be the constant one and $s=1$.
\end{proposition}

Here the tests are smooth, right $\Kt$-invariant, and constant outside
a compact set on each norm component. The exponents can be chosen
independently of the tests. In the proof $C$ may increase from line
to line. We use $N=N_* A$ for a principal level fixing $W$, keeping
the subgroups at division primes fixed. Write $\Delta_\infty$ for
the nonnegative Laplacian on the real symmetric space, with its
compact analogue on the sphere. As $b$ can be taken finite, translation
by $b$ commutes with all real differentiations. The product rule gives
$\|(1+\Delta_\infty)^a W\|_2\ll_{a,F_1,F_2}1$ for every integer $a\ge0$.
Indeed all derivatives of the two lifted tests are bounded, also in
the cusps. The same assertion holds after removing the characters.

\smallskip\noindent\emph{Measures on the torus.}
Three measures occur in the calculation, and it is useful to compare
them before estimating any periods. Let $dt_p^\circ$ give mass one to
the image of $\OO_{E,p}^\times$ in $E_p^\times/\Q_p^\times$, and let
$dt_\infty^\circ$ have mass one on $T(\R)$. Write $dt^\circ$ for their
product and use counting measure on $T(\Q)$ in passing to the quotient.
The double cosets modulo the indicated compact subgroups are indexed
by $\Cl(E)$. The stabilizer in each compact orbit is
$\OO_E^\times/\{\pm1\}$. In fact, an element of $E^\times$ whose finite
components are locally scalar times units has scalar fractional ideal
and becomes a unit after division by a rational number. If
$w_E=|\OO_E^\times|$, this gives
\[
 V_T^\circ=\vol([T],dt^\circ)=\frac{2h_E}{w_E}.
\]

For the cuspidal calculation we use the quotient $dt$ of Tate measures
in \cite[(2.2)]{W}. At each finite place the self-dual additive volume
of $\OO_{E,p}$, for the trace pairing and the standard character of
$\Q_p$, is $p^{-v_p(D_0)/2}$. Indeed the dual lattice is the local
inverse different, of index $p^{v_p(D_0)}$ over $\OO_{E,p}$, and the
two volumes multiply to one. In passing to multiplicative measure,
the proportion $\prod_{\mathfrak p\mid p}(1-1/\NN(\mathfrak p))$
of units is cancelled by the local zeta factors at one.
The group $\Z_p^\times$ has Tate volume one, and the quotient of the
two unit groups is the image used to define $dt_p^\circ$. We obtain
\[
 dt_p=p^{-v_p(D_0)/2}dt_p^\circ,\qquad
 dt_\infty=c_\infty dt_\infty^\circ
\]
with an absolute $c_\infty>0$ since $E_\infty=\C$. Consequently
\[
 V_T=\vol([T],dt)=c_\infty D_0^{-1/2}V_T^\circ
 \asymp L(1,\chi),\qquad
 dt^1=\frac{dt}{V_T}=\frac{dt^\circ}{V_T^\circ}\quad\text{on }[T].
\]
The comparison follows also from
$h_E=w_E\sqrt{D_0}L(1,\chi)/(2\pi)$. Both quotient volumes depend only on $E$. The order conductor
$f$ enters through the translated vector.
We will use $dt$ in the squared cuspidal period and $dt^\circ$ in
the unfolded Eisenstein period.

\subsection{Local integrals at the order conductor}
Let $V$ be a pure unit vector in an orthonormal spectral basis of
the cuspidal part at this level, fixed by $\Kt$. Let $\pi$ denote
the corresponding representation on $\mathrm{GL}_2$, using
Jacquet--Langlands for a division algebra. Put $T_V=2+\sqrt{\lambda_V}$
where $\lambda_V$ is the Laplace eigenvalue of $V$.
We first estimate absolute local integrals with $dt_p^\circ$.
For $p\nmid d_B$ write
$r=v_p(f)$, $j=v_p(N)$, $\kappa=1/4$, using the matrix coefficient
bound of Section~\ref{sec:prelim}. For the local unit vector $V_p$ put
\[
 m_p(t)=\langle\pi_p^B(g_p^{-1}tg_p)V_p,V_p\rangle .
\]
Take $\OO_{E,p}=\Z_p+\Z_p\omega$ and a primitive representative
$t=x+y\omega$ modulo $\Q_p^\times$, so $x,y\in\Z_p$ and
$\min(v_p(x),v_p(y))=0$. Write $n=v_p(\NN t)$ and $k=v_p(y)$,
with $v_p(0)=+\infty$.
By optimality the largest $a$ with $g_p^{-1}tg_p\in p^a\OO_p$ is
$\min(v_p(x),k-r)=\min(0,k-r)$. Indeed $p^{-a}t$ must be in
$\Z_p+p^r\Z_p\omega$, so $a\le v_p(x)$ and $a\le k-r$.
When $k\ge1$, $x$ is a unit. When $k=0$ the minimum is $-r$.
The elementary divisor exponents add to $n$, so the Cartan distance is
$n-2\min(0,k-r)=n+2(r-k)_+$. Among units
the set $k\ge i$ has measure $\ll p^{-i}$, since the additive density
of units is at least $(1-1/p)^2$. For $n>0$ primitivity forces $k=0$.
There are at most two unit cosets for each such $n$, from the two
possible orders of the valuations $(0,n)$ in the split case, or a
single coset at $n=1$ in the ramified field case. Thus
\[
 \begin{aligned}
 \int |m_p(t)|\,dt_p^\circ
 &\ll p^{3j}\left(\sum_{i=0}^r (1+2r-2i)p^{-i-2\kappa(r-i)}
       +\sum_{n\ge1}(1+2r+n)p^{-\kappa(2r+n)}\right)\\
 &\ll p^{3j}(1+r)^2p^{-2\kappa r}.
 \end{aligned}\tag{2}\label{eq:2}
\]
In the first sum the term $i=r$ includes all $k\ge r$. Factoring
out $p^{-2\kappa r}$ leaves
\[
 \sum_{i=0}^r(1+2r-2i)p^{-(1-2\kappa)i}
 \le\frac{1+2r}{1-2^{-1/2}}.
\]
In the second sum the same factor leaves, with $a=p^{-\kappa}$,
\[
 \sum_{n\ge1}(1+2r+n)a^n
 =(1+2r)\frac{a}{1-a}+\frac{a}{(1-a)^2}\ll 1+r .
\]
This proves \eqref{eq:2}, with room in the polynomial factor. There is no
coprimality assumption on $N$ and $f$. At a division prime $r=0$ and
the torus has volume at most two in this normalization.

\subsection{The cuspidal bound}
We use \cite[Theorem 2.2 and (2.3)]{W} with trivial torus character
and with the Tate normalization above. The compact real torus has bounded mass and its conjugate by $g_\infty$
fixes $V_\infty$. In the version with finite $L$-functions in
\cite[(2.3)]{W} the real integral is therefore bounded independently
of the spectral parameter. With $\pi_E$ denoting base change, set
\[
 I_p=\frac{L_p(1,\chi)L_p(1,\pi,\Ad)}
           {\zeta_p(2)L_p(1/2,\pi_E)}
       \int m_p(t)\,dt_p .
\]
Waldspurger's formula applied to $R(g)V$, and division by the
square of the torus volume, give the following inequality. The
Tamagawa mass of the automorphic quotient in \cite{W} is two, so
changing its norm to the probability norm contributes an absolute
factor. With finite $L$-functions we obtain
\[
 |\nu(V)|^2\ll_B
 \frac{|L(1/2,\pi)L(1/2,\pi\otimes\chi)|}
      {V_T^2 L(1,\pi,\Ad)}
 \prod_p |I_p|.
\]
If the local distinction condition fails the period is zero.
For $p\nmid 2d_BND$ the unramified calculation gives $I_p=1$.
Write $\alpha,\alpha^{-1}$ for the Satake parameters. At an
inert prime the torus acts through $K_p$ and $dt_p$ gives it volume
one. Also
\[
 \begin{aligned}
 L_p(1/2,\pi_E)&=\prod_{\pm}(1-\alpha^{\pm2}p^{-1})^{-1},\\
 \frac{L_p(1,\chi)L_p(1,\pi,\Ad)}{\zeta_p(2)}
 &=\frac{1-p^{-2}}{(1+p^{-1})(1-p^{-1})}
       \prod_{\pm}(1-\alpha^{\pm2}p^{-1})^{-1}.
 \end{aligned}
\]
The Euler ratio is therefore one. At a split prime put $a=p^{-1/2}$
and $\lambda=\alpha+\alpha^{-1}$. The spherical coefficients satisfy
$\phi_0=1$, $\phi_1=a\lambda/(1+a^2)$ and
$\phi_{n+1}=a\lambda\phi_n-a^2\phi_{n-1}$ for $n\ge1$. Summing this
recurrence gives
\[
 1+2\sum_{n\ge1}\phi_n=
 \frac{(1-a^2)(1+a\lambda+a^2)}
 {(1+a^2)(1-a\lambda+a^2)},
\]
the reciprocal of the Euler ratio. In detail, with
$S_\phi=\sum_{n\ge0}\phi_n$, summing from $n=1$ gives
\[
 S_\phi-1-\phi_1=a\lambda(S_\phi-1)-a^2 S_\phi,\qquad
 S_\phi=\frac{1+\phi_1-a\lambda}{1-a\lambda+a^2}.
\]
Thus the integral is $2S_\phi-1$. In the local factors,
$L_p(1/2,\pi_E)=(1-a\lambda+a^2)^{-2}$ and
\[
 (1-\alpha^2a^2)(1-\alpha^{-2}a^2)
 =(1-a\lambda+a^2)(1+a\lambda+a^2).
\]
These identities give the same expression for the reciprocal.
Absolute convergence follows from
the local exponent bound $7/64$. At the remaining primes the Euler
ratio is $O(1)$ by the same local parameter bounds since $2(7/64)<1$.
At the fixed division places only finitely many types occur. Thus \eqref{eq:2} gives
\[
 \prod_p|I_p|\ll_{B,U,\epsilon}
 (ND)^\epsilon N^3 D_0^{-1/2} f^{-2\kappa}.
\]
To see the three factors explicitly, write $j_p=v_p(N)$ and
$r_p=v_p(f)$. The product of $p^{3j_p}$ over the split places of
$B$ is at most $N^3$, the Tate factors multiply to $D_0^{-1/2}$,
and $\prod_p p^{-2\kappa r_p}=f^{-2\kappa}$. The remaining loss is
at most $C^{\omega(2d_BND)}\prod_{p\mid f}(1+r_p)^2$ up to a fixed
factor. Section~\ref{sec:prelim} bounds this by $O_\epsilon((ND)^\epsilon)$.
This multiplication is valid also when $p$ divides both $N$ and $f$.

The analytic conductors of $\pi$ and $\pi\otimes\chi$ are respectively
$\ll_{B,U}(NT_V)^C$ and $\ll_{B,U}(NT_V)^C D_0^2$.
At finite split places the two principal exponents are bounded by
$j$ and $j+v_p(D_0)$ before applying \cite[Theorem 1.2]{MY}.
The twist is indeed trivial on the determinants contributed by the
deeper subgroup. We only need a polynomial lower bound for the adjoint value, as in
\cite[Theorem 3]{Br}. For clarity put
\[
 R_\pi(s)=L(s,\pi\times\widetilde\pi)
   =\zeta(s)L(s,\pi,\Ad)=\sum_{n\ge1}a(n)n^{-s}.
\]
Its coefficients are nonnegative by exponentiating the logarithmic
series in \cite[Lemma 2.2]{ST}. At unramified primes summing the
two-parameter geometric series gives
\[
 R_{\pi,p}(s)=(1-p^{-2s})^{-1}
       \sum_{j\ge0}|\lambda_\pi(p^j)|^2p^{-js},
\]
where $\lambda_\pi(p^j)$ denotes a normalized Hecke eigenvalue.
Thus $a(l^2)\ge1$ for $(l,N_\pi)=1$, where $N_\pi$ is the finite
conductor. Take a nonnegative smooth $w$ supported in $(1,2)$,
equal to one on $[5/4,7/4]$. For $\sqrt X$ sufficiently large compared
with $N_\pi$, use just the squares of $l\equiv1\bmod N_\pi$ in
$[5X/4,7X/4]$. Then
\[
 X^{1/2}/N_\pi\ll\sum_n a(n)w(n/X)
  =\widehat w(1) X L(1,\pi,\Ad)+O\big((NT_V)^{C_2}X^{1/4}\big).
\]
Here $\widehat w$ denotes Mellin transform. For the equality move the
line from two to $1/4$ across the simple pole at one. The polynomial
bound on this line follows from Rankin--Selberg convexity and
$\mathcal C(\pi\times\widetilde\pi)\ll\mathcal C(\pi)^4$
by \cite[Lemma 2.1]{ST}. Take $X=(C_3 NT_V)^{C_4}$ with $C_3,C_4$
fixed sufficiently large so the error is less than half the lower
bound. This proves $L(1,\pi,\Ad)^{-1}\ll_{B,U}(NT_V)^C$.

We use Siegel's estimate $V_T^{-1}\ll_\epsilon D_0^\epsilon$.
By \cite[Theorem 1.1]{MV} for the twist and convexity for the other
factor, for some $\delta>0$,
\[
 |L(1/2,\pi)L(1/2,\pi\otimes\chi)|
 \ll_{B,U}(NT_V)^C D_0^{1/2-2\delta}.
\]
In the squared period the powers of the field discriminant
combine as $D_0^{-1/2}D_0^{1/2-2\delta}=D_0^{-2\delta}$.
Using the estimates with smaller $\epsilon$ to absorb $V_T^{-2}$,
and taking the square root, we obtain
\[
 |\nu(V)|\ll_{B,U,\epsilon}
 (NT_V)^C D^\epsilon D_0^{-\delta}f^{-\kappa}.
\]

\subsection{The continuous spectrum}\label{sec:eis}
Only $B=\Mat_2(\Q)$ requires this step. We give the unfolding to
retain the conductor saving when $E$ is fixed. Take the standard
maximal order. Write $s'=1/2+iu$ on the unitary axis. Use the
uncompleted Eisenstein series $E_\Phi(\cdot,s')$ formed from a
flat section with transformation law
\[
 \Phi_{s'}\left(\begin{pmatrix}a&b'\\0&d\end{pmatrix}k\right)
 =\eta(a/d)|a/d|^{s'}\Phi(k),
\]
where $\eta$ is a finite order Hecke character of $\Q$ and $\Phi$ is
a tensor product of unit vectors in the compact picture. Right
principal invariance forces the conductor of $\eta$ to divide $N$.
Indeed at a point of nonzero value conjugate the principal subgroup by
the compact argument and use its diagonal elements. On the real
compact group right $\Kt$-invariance gives bounded absolute value,
including on the other component. At $p$ the sup norm is at most
$[K_p:K_p(p^j)]^{1/2}\le p^{3j/2}$.

Conjugate the embedding by a rational matrix and left multiply $g$
by the same matrix, so the row $e_2t$ gives the coordinates of
$t$ in the integral basis $(\omega,1)$ of $\OO_E$, where $e_2=(0,1)$.
This uses the identification of the rational row module with $E$.
Left multiplication of $g$ by an element of $T(\A)$ leaves the period
unchanged. We can thus arrange
\[
 \{t:e_2t g_p\in\Z_p^2\}=\cR_p,\qquad
 \|e_2t g_\infty\|_2=|t|_\C .
\]
Indeed the lattice on the left has multiplier ring $\cR_p$ by
optimality. Scale it so that its $\OO_{E,p}$-span is $\OO_{E,p}$.
It contains a unit since, in the split case, the union of the two
proper subspaces where one coordinate vanishes modulo $p$ cannot
cover its reduction. Dividing by that unit leaves a lattice between
$\Z_p$ and $\OO_{E,p}$, hence a ring $\Z_p+p^a\OO_{E,p}$ equal to
its own multiplier ring. The real norm is proportional to the complex
modulus by rotation invariance. These choices give
$|\det g_p|_p=p^r$ and $|\det g_\infty|=\sqrt{D_0}/2$ by covolumes.

For the unfolding use $dt^\circ$, with $V_T^\circ=2h_E/w_E$ as
above. Let $P_0$ be the upper triangular subgroup modulo scalars.
The map $P_0(\Q)x\mapsto[e_2x]$ identifies
$P_0(\Q)\backslash G(\Q)$ with the rational projective line. The
nonzero elements of the row module are $E^\times$, and two of them
give the same point precisely when their ratio lies in $\Q^\times$.
Thus the map $T(\Q)\to P_0(\Q)\backslash G(\Q)$ is bijective. For
$\Re s'>1$ the series converges absolutely and uniformly on the compact
torus orbit. With $T(\Q)$ given counting measure, we get
\[
 \begin{aligned}
 V_T^\circ\nu(E_\Phi(\cdot,s'))
 &=\int_{[T]}\sum_{\xi\in T(\Q)}\Phi_{s'}(\xi tg)\,dt^\circ\\
 &=\int_{T(\A)}\Phi_{s'}(tg)\,dt^\circ
 =\prod_v\int_{T(\Q_v)}\Phi_{s',v}(tg_v)\,dt_v^\circ .
 \end{aligned}
\]
In particular only the first power of the quotient volume occurs
in the Eisenstein period.
The absolute value of the inducing factor on the unitary axis is
$|\det(tg_v)|_v^{1/2}/\|e_2tg_v\|_v$ with the sup norm at finite
places. The real integral is $O(D_0^{1/4})$. In the notation of \eqref{eq:2},
$\|e_2tg_p\|_p=p^{(r-k)_+}$ by the lattice identity, so the integrand
is bounded by
\[
 p^{3j/2}p^{r/2-n/2-(r-k)_+}.
\]
In the unit layer $k=i<r$ the measure costs $O(p^{-i})$.
After removing $p^{3j/2}$ this gives $O(p^{-i+r/2-(r-i)})=
O(p^{-r/2})$ for each $i$. The layer $k\ge r$ costs
$O(p^{-r+r/2})$, and for $n>0$ we have $k=0$. In total the absolute
integral is bounded by a constant times
\[
 p^{3j/2}\left(\sum_{i=0}^{r-1}p^{-r/2}+p^{-r/2}
 +2\sum_{n\ge1}p^{-r/2-n/2}\right)
 \ll p^{3j/2}(1+r)p^{-r/2}.
\]
This calculation includes $r=0$, with the first sum empty.

For $p\nmid ND$ take the normalized spherical section. The local
integral then equals
\[
 L_p(s',\eta)L_p(s',\eta\chi)/L_p(2s',\eta^2).
\]
At an inert prime this is one. At a split prime it is
$1+2\sum_{n\ge1}(\eta(p)p^{-s'})^n$, by the two nonunit cosets
at each $n$. Indeed, writing $a=\eta(p)p^{-s'}$, the sum is
$(1+a)/(1-a)=(1-a^2)/(1-a)^2$ for split $p$. When $p$ is inert
the denominator in the last expression becomes $(1-a)(1+a)$.
These identities give a meromorphic continuation of the expression
for the period. The finitely many remaining integrals are holomorphic
for $\Re s'>0$, by the same geometric sum with $p^{-n\Re s'}$ in
place of $p^{-n/2}$. The Eisenstein series is regular on the unitary
axis by \cite[Section 9.3]{BBK}.
The inverse of each omitted Euler ratio is bounded on that axis.
Consequently
\[
 |\nu(E_\Phi(\cdot,1/2+iu))|
 \ll_\epsilon (ND)^\epsilon N^{3/2}D_0^{-1/4} f^{-1/2}
 \left|\frac{L(1/2+iu,\eta)L(1/2+iu,\eta\chi)}
 {L(1+2iu,\eta^2)}\right|.
\]
The factor in the field discriminant here is
\[
 \frac{D_0^{1/4}}{V_T^\circ}
 =\frac{w_E D_0^{1/4}}{2h_E}\ll_\epsilon D_0^{-1/4+\epsilon},
\]
using $h_E\gg_\epsilon D_0^{1/2-\epsilon}$. The local integrals in this
unfolding have unit mass normalization at finite places, so there
is no additional different factor.
The classical line-one estimate for Dirichlet $L$-functions
(with Siegel's bound for a possible exceptional zero) bounds the
reciprocal by a polynomial in $N(2+|u|)$, with value zero at a pole.
Since the conductor of $\eta\chi$ divides $ND_0$, the
$\mathrm{GL}_1$ case of \cite[Theorem 1.1]{MV} gives
\[
 |\nu(E_\Phi(\cdot,1/2+iu))|
 \ll_\epsilon (N(2+|u|))^C D^\epsilon D_0^{-\delta}f^{-1/2}
\]
after decreasing $\delta$ if necessary.

\subsection{Summation in the real spectral parameter}
\begin{proof}[Proof of Proposition~\ref{prop:single}]
The number of continuous families in the preceding normalization
is polynomial in $N$, since $\eta$ has conductor dividing $N$
and the compact picture at level $N$ has dimension at most the
principal index. The number of cuspidal basis vectors with $T_V\le H$
is $\ll_{B,U}(NH)^C$. We give a crude proof to make the level
uniformity clear.

At level $N$ we have a cover, in the orbifold sense, of degree
$\ll_{B,U} N^C$ of a fixed finite union of real quotients. For a compact
base, subdivide a fixed finite coordinate atlas into pieces of
diameter at most $c/H$ and lift to the cover. We may first pass to a
fixed torsion-free cover. Use coordinate squares with bounded overlap
and uniformly bounded metric distortion after rescaling. The integral
of a function over each lifted square gives a linear functional.
If all these integrals vanish, the Poincar\'e inequality on squares
implies
\[
 \|v\|_2^2\ll c^2 H^{-2}\|\nabla v\|_2^2\ll c^2\|v\|_2^2
\]
on the indicated spectral span. Taking $c$ small proves injectivity
into a space of dimension polynomial in $N,H$.

In the split case truncate each cusp in fixed base coordinates at
height $Y=C_1 H$ times the covering degree, increasing $C_1$ to
account for the finitely many base widths. In every lifted cusp,
the constant Fourier term of a cuspidal function is zero. For width
$w$, periodic Poincar\'e in the horizontal variable gives
\[
 \int_Y^\infty\!\int_0^w |v|^2\,\frac{dx\,dy}{y^2}
 \le \frac{w^2}{4\pi^2 Y^2}
       \int_Y^\infty\!\int_0^w |\partial_x v|^2\,dx\,dy .
\]
The widths are at most the base widths times the degree. Since
$\|\nabla v\|_2^2\le H^2\|v\|_2^2$, the omitted mass is at most
$\|v\|_2^2/4$ for large $C_1$. Cover the remaining cusp strips by
coordinate squares of Euclidean side comparable to $c/H$, with
bounded overlap. The hyperbolic Poincar\'e constants on these squares
are $\ll c^2/H^2$ since the base cusp heights are bounded below.
Their number is polynomial in $N,H$, giving the asserted bound.

\smallskip\noindent\emph{Plancherel measure.}
Write $H_V=T_V$ in the cuspidal spectrum and $H_V=2+|u|$ in the
continuous spectrum. We use the compact picture of
\cite[(9.5)--(9.6)]{BBK}, with probability Haar measure on the
maximal compact group. We specify the scalar in the continuous
part since we use the uncompleted series of
Section~\ref{sec:eis} and probability measure on $\XX$.
Put $\widehat W(V)=\int_{\XX} W\overline V\,d\mu$, with the
usual spectral interpretation on the continuous part. Omitting
the characters, our spectral measure is given, for $G_0\ge0$, by
\[
 \int G_0(V)\,d\mathcal P
 =\sum_{V\ {\rm cusp}}G_0(V)
  +\mathbf1_{B=\Mat_2(\Q)}
   \frac{c_{\rm Pl}}{4\pi}\sum_\eta\sum_{\Phi\in\mathcal B_\eta(N)}
     \int_{\R}G_0(E_\Phi(\cdot,1/2+iu))\,du ,
\]
where $\mathcal B_\eta(N)$ is an orthonormal basis of sections
of the prescribed level and real type. The integral over all of
$\R$ includes both Weyl-related parameters. The scalar $c_{\rm Pl}$
comes from the choice of Haar measures in the adelic expansion.
The measure on the inducing characters uses probability on the
compact norm-one id\`ele class group and $dy/y$ on its positive
real factor. Fourier expansion on the compact factor therefore
uses counting measure on its dual. Taking principal-level
invariants amounts to projecting each compact-picture space
onto its invariants. This changes the set of sections and leaves
the scalar independent of $N$.

To determine it, take $N=1$ on the modular surface. The spherical
section of value one gives
\[
 E(z,s')=\sum_{\gamma\in\Gamma_\infty\backslash\mathrm{PSL}_2(\Z)}
             \operatorname{Im}(\gamma z)^{s'},
\]
where $\Gamma_\infty$ stabilizes the cusp at infinity. For
$dA_{\rm hyp}=dx\,dy/y^2$ we have
\[
 V_1=\int_{Y(1)}dA_{\rm hyp}
    =\int_{-1/2}^{1/2}\frac{dx}{\sqrt{1-x^2}}=\frac\pi3,\qquad
 d\mu_1=V_1^{-1}dA_{\rm hyp}.
\]
With $E_u=E(\cdot,1/2+iu)$, the continuous part of the classical
Selberg expansion (see \cite{Go}) is
\[
 \begin{aligned}
 P_{\rm cont}W
  &=\frac1{4\pi}\int_\R
     \langle W,E_u\rangle_{dA_{\rm hyp}}E_u\,du\\
  &=\frac{V_1}{4\pi}\int_\R\langle W,E_u\rangle_{\mu_1}E_u\,du .
 \end{aligned}
\]
Thus $c_{\rm Pl}=\pi/3$ with our uncompleted series. Only the
independence of this factor from the level will be used.

\smallskip\noindent\emph{Summing the periods.}
The cuspidal and Eisenstein bounds give
\[
 |\nu(V)|\ll (NH_V)^C D^{-c_0}
 \quad\text{for any fixed }0<c_0<\min(\delta,\kappa/2).
\]
Here $D=D_0 f^2$ allows us to absorb the $\epsilon$-loss.
Cauchy--Schwarz and Plancherel give, for a sufficiently large
fixed integer $a$,
\[
 \begin{aligned}
 \int |\widehat W(V)\nu(V)|\,d\mathcal P
 &\ll N^C D^{-c_0}\|(1+\Delta_\infty)^a W\|_2
      \left(\int H_V^{2C-4a}\,d\mathcal P\right)^{1/2}\\
 &\ll_{B,U,F_1,F_2} N^{C'}D^{-c_0}.
 \end{aligned}
\]
For the last integral, choose $b_0$ so that the spectral mass of
$R\le H_V<2R$ is $O(N^{b_0}R^{b_0})$ in both spectra. Its contribution
before taking the square root is $\ll_a N^{b_0}R^{b_0+2C-4a}$.
The sum over $R=2^j$, $j\ge0$, converges as soon as $4a>b_0+2C$.
The number $a$ is fixed independently of the discriminant. To justify
integration over the torus, first truncate the spectral expansion.
For each fixed packet and finite level the truncations converge in
all Laplace Sobolev norms and hence locally uniformly by elliptic
regularity. The torus quotient is compact. Thus the truncated periods
converge to the desired period, and the displayed absolute bound
passes to the limit. This proves \eqref{eq:1}.
\end{proof}

\subsection{The terms from characters}
Call a test centered if it has zero integral on each norm class.
Equivalently, its lift is orthogonal to every automorphic character,
including those of deeper level, by averaging the latter over $U$.
\begin{corollary}\label{cor:small}
At maximal level the two marginals converge weakly to $\mu_K$.
For centered tests at any fixed level $U$,
\[
 |\nu_s(F_1\otimes F_2)|\ll_{B,U,F,\epsilon}
 A^{-1/4+\epsilon}+A^{C_1}D^{-c_0}.
\]
If one test is centered and the other is a norm character the bound is
$O_{B,U,F}(D^{-c_0})$, uniformly in $s$.
\end{corollary}
\begin{proof}
At $U=K$ the only character is constant. Apply \eqref{eq:1} to a single
test, using translation invariance of $dt^1$ for the other marginal.
This proves convergence on smooth compactly supported functions,
and hence weak convergence since the limit has mass one.
For a character $\psi$ in the second coordinate the joint period is
$\psi(s)\nu(F_1\psi)$. The product $F_1\psi$ is centered, proving
the last assertion by \eqref{eq:1}. The reverse order follows by reindexing.

For two centered tests only the character projection of $W$ remains
after \eqref{eq:1}. Its characters must be trivial on $U\cap bUb^{-1}$. At
all places outside a fixed set the unit norms of this subgroup are
surjective, by Section~\ref{sec:spectral}. Thus these characters range
over a fixed finite set, since local square class groups are finite.
For each such character $\psi$, $F_1\overline\psi$ remains orthogonal to
all characters. Enlarge the fixed principal level of the two tests
to accommodate this twist. On each noncharacter constituent the
operator between fixed-level vectors is the product of local compressions
of the translation. At a split prime of Cartan distance $\ell=v_p(A)$
the bound of Section~\ref{sec:spectral} applies to the operator norm
by taking a supremum over both unit vectors. The factors $p^{3j}$
for the fixed test level have bounded product. Division places cost at
most one, and their contribution to $A$ divides $d_B$. Plancherel gives
\[
 |\langle W,\psi\rangle|
 \ll_{B,U,F} \prod_{p\nmid d_B}(1+v_p(A))p^{-v_p(A)/4}
 \ll_{B,U,F,\epsilon} A^{-1/4+\epsilon}.
\]
Here the first pairing is a matrix coefficient of the two tests after
twisting one of them, and $|\nu(\psi)|\le1$. Summing proves the claim.
\end{proof}

Fix $0<\delta_0<\min(1/10,c_0/(2C_1))$ with $C_1\ge1$.
This proves the required decay for centered tests whenever
$A\le D^{\delta_0}$ and $A\to\infty$. Henceforth $A>D^{\delta_0}$.
After rescaling we take $\|F_i\|_\infty\le1$.

\section{An average preserving the packet}\label{sec:split}
For $A>D^{\delta_0}$ we shall average over two opposite translations
at each split prime. Their common stabilizer determines both the
level of the average and the congruences used in the count. We first
specify the interval of primes and the number of choices. The primes
themselves will be selected in Section~\ref{sec:mom}.

\subsection{The auxiliary primes}
For the rest of the proof set
\[
 \gamma=\min\{\delta_0/40,10^{-5}\},\qquad
 \alpha=\begin{cases}
 \gamma & A\le D^{1/2-5\gamma},\\
 6\gamma& A>D^{1/2-5\gamma}.
 \end{cases}
\]
For large $D$ the primes considered below avoid all fixed bad primes, including those of $U$. The second range allows a coarser level to accommodate the count near $A=\sqrt D$.
Put
\[
 P=\exp((\log D)^{1/10}),\qquad L=2\log P,\qquad
 r=\left\lfloor\frac{(1/2-\alpha)\log D}{2\log(2P)}\right\rfloor .
\]
Denote by $\mathcal P_0$ the set of primes $p$ in $[P,2P]$ with
$\chi(p)=1$ and $p\nmid6A d_B D$.
\begin{lemma}\label{lem:split}
For sufficiently large $D$,
\[
 \#\mathcal P_0
  =\#\{p\in[P,2P]:\chi(p)=1,\ p\nmid6A d_B D\}
  \gg_B \frac{P}{\log P} .\tag{3}\label{eq:3}
\]
Consequently, for every $0\le j<r$ and every choice of distinct
$p_1,\ldots,p_j$ from $\mathcal P_0$,
\[
 \mathcal P_j=\mathcal P_0\setminus\{p_1,\ldots,p_j\}
 \quad\text{satisfies}\quad \#\mathcal P_j\gg_B P/\log P .
\]
\end{lemma}
\begin{proof}
We record the precise analytic input. The Dirichlet nonvanishing
theorem of \cite{Z}, applied to the primitive nonprincipal quadratic
character $\chi$ of conductor $q=D_0$, gives
\[
 L(z,\chi)\ne0\qquad(\Re z>7/8).
\]
The exclusion of the pole of the principal character in that theorem
is automatic here. We only use this assertion in the proof of \eqref{eq:3}.
When $E$ is fixed the prime number theorem in progressions for its
fixed modulus suffices. We give the uniform calculation, since a bound
providing just $r$ primes would not suffice for the spectral estimate
in Section~\ref{sec:mom}.

Set $z_t=2+it$. The closed disc of radius $R=70/64$ about $z_t$ lies in $\Re
z\ge29/32$. Choose a holomorphic logarithm $h_t(z)$ of $L(z,\chi)$ on a neighborhood
of that disc, with value at the center given by the Euler product. Thus
\[
 |h_t(z_t)|\le\sum_p\sum_{k\ge1}\frac{1}{k p^{2k}}=\log\zeta(2).
\]
The character sum $S_\chi(x)=\sum_{n\le x}\chi(n)$ is bounded by $q$ by periodicity.
Partial summation gives
\[
 L(z,\chi)=z\int_1^\infty S_\chi(x)x^{-z-1}\,dx,\qquad \Re z>0 .
\]
In particular on the disc we have
\[
 |L(z,\chi)|\le q|z|\int_1^\infty x^{-\Re z-1}\,dx
   =q|z|/\Re z\ll q(2+|t|).
\] Put $H_t=\max_{|z-z_t|\le R}\Re
h_t(z)$. Then $H_t\le\log(Cq(2+|t|))$. Applying Borel--Carath\'eodory with
$R_1=69/64$ gives
\[
 \max_{|z-z_t|\le R_1}|h_t(z)|
 \le\frac{2R_1}{R-R_1}H_t+\frac{R+R_1}{R-R_1}|h_t(z_t)|
 \ll\log(q(2+|t|)).
\]
For $15/16\le\sigma\le2$ the distance from $\sigma+it$ to $z_t$ is at most $68/64$.
Cauchy's estimate on a circle of radius $1/64$ now gives
\[
 \left|\frac{L'}{L}(\sigma+it,\chi)\right|
 \ll\log(q(2+|t|)),\qquad 15/16\le\sigma\le2.
\]

Fix $0\le w\in C_c^\infty((1,2))$ of positive integral. Its Mellin transform
$\widehat w(z)=\int_0^\infty w(x)x^{z-1}dx$ decays rapidly on fixed vertical strips.
By Mellin inversion and the bound just obtained, shifting without crossing a pole
gives
\[
 \begin{aligned}
 \sum_{n\ge1}\Lambda(n)\chi(n)w(n/P)
 &=\frac1{2\pi i}\int_{(2)}
    -\frac{L'}{L}(z,\chi)\widehat w(z)P^z\,dz\\
 &=\frac1{2\pi i}\int_{(15/16)}
    -\frac{L'}{L}(z,\chi)\widehat w(z)P^z\,dz\\
 &\ll_w P^{15/16}\log(2q).
 \end{aligned}
\]
This is $o(P)$ uniformly since
\[
 P^{-1/16}\log(2q)\le \log(2D)\exp\big(-(\log D)^{1/10}/16\big)=o(1)
\]
as $D\to\infty$. For comparison the prime number theorem gives
\[
 \sum_n\Lambda(n)w(n/P)=P\widehat w(1)+o(P).
\] Prime powers of exponent at least two contribute $O_w(\sqrt P\log^2P)$ to
either sum. Deleting the primes dividing $N_{\rm exc}=6Ad_BD$ costs at most
\[
 \|w\|_\infty\sum_{p\mid N_{\rm exc}}\log p
 \le \|w\|_\infty\log N_{\rm exc}\ll_{B,w}\log D=o(P),
\]
where $A\le\sqrt{D/3}$. On the remaining
primes the splitting indicator is $(1+\chi(p))/2$, so
\[
 \sum_{\substack{P\le p\le2P\\p\nmid N_{\rm exc},\ \chi(p)=1}}
 w(p/P)\log p=\tfrac12 P\widehat w(1)+o(P).
\]
Each summand is at most $\|w\|_\infty\log(2P)$. Hence there are $\gg_w P/\log P$
choices. Since the weights are fixed, this proves \eqref{eq:3}. Finally
\[
 \frac{r}{P/\log P}\ll\frac{\log D}{P}
 =(\log D)\exp(-(\log D)^{1/10})=o(1).
\]
Deletion of any $j<r$ choices therefore leaves the asserted lower
bound, independently of the rule for choosing them.
\end{proof}

For any choice of $r\asymp L^9$ distinct primes $p_1,\ldots,p_r$ as in \eqref{eq:3}, set
\[
 M=\prod_{i=1}^r p_i^2,\qquad m=\prod_{i=1}^r p_i=\sqrt M.
\]
Then $P^{2r}\le M\le(2P)^{2r}\le D^{1/2-\alpha}$ and $\log M=rL+O(r)$. In particular
$M=D^{1/2-\alpha+o(1)}$.

Here the relative sizes of the parameters matter more than their constants.
Put $X_D=\log D$. Then $L=2X_D^{1/10}$ and
\[
 r=\frac{(1/2-\alpha)X_D}{L+2\log 2}+O(1)
 \asymp L^9,\qquad
 0\le (1/2-\alpha)X_D-rL\ll r+L.
\]
Replacing $P$ by any prime in $[P,2P]$ changes its contribution to $\log M$
by at most $2\log 2$. Thus the loss $O(r+L)$ is $o(\log M)$, even though
the number of primes tends to infinity.

\subsection{Two choices at every prime}
At a candidate prime $p$ we have $p\nmid f$ and $E_p$ is split.
The two primitive idempotents of $g_p^{-1}\cR_p g_p$ decompose
$\Z_p^2$ into free rank one summands. We may diagonalize the order by
changing $g$ on the right by an element of $K_p\subset U$.
Do this at all candidate primes before choosing any of them.

For the primes selected successively in Section~\ref{sec:mom} let $b_i$
equal $\operatorname{diag}(p_i,1)$ at $p_i$ and one elsewhere. For
$\sigma\in\{\pm1\}^j$ set $b_\sigma=\prod_{i\le j}b_i^{\sigma_i}$ and
\[
 C_j(F_1,F_2)(x,y)=2^{-j}\sum_{\sigma\in\{\pm1\}^j}
 F_1(xb_\sigma)F_2(yb_\sigma).
\]
At $j=0$ this means $F_1(x)F_2(y)$. Since $gb_\sigma=u_\sigma g$ for a
finite torus element $u_\sigma$ commuting with $s$, translation of $dt^1$
gives the identity
\[
 \int_{[T]}C_r(F_1,F_2)(tg,tsg)\,dt^1=\nu_s(F_1\otimes F_2).\tag{4}\label{eq:4}
\]
Let $K^{[j]}$ equal $K$ with the first $j$ chosen factors replaced by
the subgroups diagonal modulo $p_i$. Put $U^{[j]}=U\cap K^{[j]}$.
At a selected prime the two conjugate compact groups impose divisibility
by $p_i$ on the two off-diagonal entries respectively. Hence
$C_j$ is right $U^{[j]}\Kt$-invariant in each variable. Counting
ordered pairs of distinct lines over $\mathbf F_p$ gives
\[
 [U:U^{[r]}]=[K:K^{[r]}]=\prod_{i\le r}p_i^2(1+1/p_i)
       =M^{1+o(1)} .\tag{5}\label{eq:5}
\]
At the selected primes all conjugated order units are diagonal.
Elsewhere $K^{[r]}$ has the full factor. Thus the finite labels at
this auxiliary level over $K$ may be counted using $H$. More precisely
the index set for the integral in \eqref{eq:4} can be taken to be
\[
 H_U=T(\Q)\backslash T(\A_f)/(T(\A_f)\cap g_f U g_f^{-1}).
\]
The map $H_U\to H$ is surjective with equal fiber sizes at most $[K:U]$.
Indeed the index of the subgroup cut out of the maximal-level stabilizer
is at most $[K:U]$, and the additional selected primes do not shrink it.
We will count the coarse indices and use this uniform projection.

\section{High moments of the joint average}\label{sec:mom}

\begin{proposition}\label{prop:haar}
Let $F_1,F_2$ be fixed real tests as above, orthogonal to all automorphic
characters. For each packet and shift in the large shift range we can choose
distinct primes $p_1,\ldots,p_r$ from $\mathcal P_0$, depending on
$F_1,F_2$, so that for every fixed $\tau,\epsilon>0$,
\[
 \mu^2\{|C_r(F_1,F_2)|>\tau\}\ll_{F_1,F_2,\tau,\epsilon} M^{-1+\epsilon} .\tag{I}\label{eq:I}
\]
The choice can be made independently of $\tau,\epsilon$.
\end{proposition}

Normalize $\|F_1\|_\infty,\|F_2\|_\infty\le1$. On the real
symmetric space we use bounded derivatives only up to order two.
Smooth compactly supported functions plus functions of the norm
class have this property.

The two tests will share the same primes. We first study each
test paired with itself, since the even moments of $C_j(F,F)$
have a positivity property that will be used in
Lemma~\ref{lem:cond}. For $F\in\{F_1,F_2\}$ put
\[
 C_{j,F}=C_j(F,F),\qquad a_{j,F}(t)=\int_{\XX^2}|C_{j,F}|^t\,d\mu^2
 \qquad(t\ge2\text{ even}).
\]
We suppress $F$ in $a_j(t)$ when it is fixed. We keep the index
$F$ on $C_{j,F}$ to distinguish the self-pairing from the
two-variable average $C_j(F_1,F_2)$.

\subsection{Signed Hecke averages}
Suppose $p_1,\ldots,p_j$ have been chosen. This fixes both
$C_{j,F_1}$ and $C_{j,F_2}$ and the level on which we work.
All the remaining primes act on this same space.
For a candidate next prime $p$, write $b$ for its translation, and let
$T_p$ be probability convolution on $K_pb^2K_p$. It is self-adjoint,
since the Cartan distance is two and the coset is invariant under inversion.
On $\XX/(U^{[j]}\Kt)$ let $\Pi$ be the orthogonal projection onto the span
of the automorphic characters and put $H_p=T_p-\Pi$. The image of the level
under the reduced norm is unchanged, since at each earlier prime the
diagonal units still give all unit determinants. Thus $\Pi$ is conditional
expectation onto the same finite set of norm components throughout.
Every such character is quadratic or trivial and $b^2$ has square norm.
It follows that $T_p\Pi=\Pi T_p=\Pi$. In particular,
\[
 \|H_p\|_{2\to2}\le 1,\qquad
 \|H_p\|_{1\to1},\ \|H_p\|_{\infty\to\infty}\le2.
\]
Both $T_p$ and $\Pi$ are contractions on the endpoint spaces because
they are probability averages preserving the integral.

Write $\mathcal P_j$ for the primes available at this stage, excluding
the $j$ primes already chosen. By Lemma~\ref{lem:split},
$|\mathcal P_j|\gg P/\log P$ uniformly for $j<r$. Let $\mathcal D$ be
the sum of the two nonnegative Laplacians on the product of real symmetric
spaces, and write $W=\exp(-D^{-4}\mathcal D)$. This heat operator commutes
with the Hecke operators and $\Pi$ in the two variables. It is a contraction
on every $L^q$, $1\le q\le\infty$, by the positive heat kernel on the
sphere or hyperbolic plane, descended to the quotient. Equivalently one
can work on a torsion-free finite cover and restrict to invariant functions.

For each $p$ the three operators to be estimated are
\[
 H_p\otimes\Pi,\qquad \Pi\otimes H_p,\qquad H_p\otimes H_p .
\]
For a given choice of tensor factors write $S_{k,p}$ for the
operator, with $k$ copies of $H_p$. The signs in the following
estimate will depend on the particular moment under consideration.

\begin{lemma}[Signed Hecke averages]\label{lem:signed}
Fix $0\le j<r$ and any list of $j$ distinct primes in $\mathcal P_0$.
Choose the same positions for the $k$ copies of $H_p$ throughout
$\mathcal P_j$.
For every family of scalars $(\varepsilon_p)_{p\in\mathcal P_j}$
with $|\varepsilon_p|\le1$ we have
\[
 \left\| \frac{1}{|\mathcal P_j|}
 \sum_{p\in\mathcal P_j}\varepsilon_p W S_{k,p}\right\|_{2\to2}
 \ll (\log D)e^{-kL/2}.\tag{6}\label{eq:6}
\]
The implied constant is independent of $j$, the preceding primes
and the coefficients $\varepsilon_p$.
\end{lemma}
\begin{proof}
Consider a noncharacter spectral constituent $\pi$ on one factor with
Laplacian eigenvalue $\lambda_\pi\ge0$. At each candidate prime it is
spherical. If $\alpha_p,\alpha_p^{-1}$ are its unitary-normalized
Satake parameters, put $c_\pi(p)=\alpha_p^2+1+\alpha_p^{-2}$.
The eigenvalue of $H_p$ is
\[
 h_\pi(p)=\frac{c_\pi(p)-p^{-1}}{p+1}.
\]
Indeed, for the probability operator $T_{p,1}$ at distance one, counting
backtracking paths gives $T_{p,1}^2=(1+pT_p)/(p+1)$. Substitution of
the eigenvalue $\sqrt p(\alpha_p+\alpha_p^{-1})/(p+1)$ gives
\[
 \frac{(p+1)\,p(\alpha_p+\alpha_p^{-1})^2/(p+1)^2-1}{p}
 =\frac{p(\alpha_p^2+1+\alpha_p^{-2})-1}{p(p+1)}.
\]
This accounts for the term $-p^{-1}$ in the numerator of $h_\pi(p)$.

In the continuous spectrum the inducing characters are unitary, so
$|c_\pi(p)|\le3$. For a cuspidal transfer to $\mathrm{GL}_2$, still denoted
by $\pi$, take its symmetric square $\pi'$
by \cite{GJ}. In the dihedral case $\pi$ is induced from a unitary Hecke
character and again $|c_\pi(p)|\le3$. Otherwise $\pi'$ is cuspidal with
unramified trace $c_\pi(p)$. We have
$\log\mathcal C(\pi')\ll_{B,U}\log(D(2+\lambda_\pi))$.
In fact the level used at step $j$ contains principal congruence
of level $N_j=N_*\prod_{i\le j}p_i$ at the split places of $B$.
Every candidate gives $\prod_{i\le j}p_i\le(2P)^r\le D^{1/4}$.
Thus the finite conductor of $\pi$ is $\ll_{B,U}N_j^2$ by
Section~\ref{sec:spectral}. For a two-dimensional Weil--Deligne
parameter $(V,N_{\rm mon})$ with inertia group $I_p$, write its
Artin exponent as
\[
 a(V,N_{\rm mon})
 =\operatorname{Swan}(V)
   +\dim V-\dim\big((\ker N_{\rm mon})^{I_p}\big).
\]
For every ramification group acting trivially on $V$ the corresponding
codimension in $\operatorname{Sym}^2 V$ is zero. Otherwise it is at most
three, while the codimension in $V$ is at least one. Summing with the
nonnegative weights in the Swan conductor bounds that term by three
times its original value. The last codimension satisfies the same
inequality, since its vanishing means both trivial inertia and zero
monodromy. Hence the local conductor exponent of the lift is at most
three times the original exponent. At infinity the new parameters
have size $O(1+\sqrt{\lambda_\pi})$.

At $\sigma=1+1/\log P$ we may now apply \cite[Lemmas 2.1--2.3,
especially (2.14)]{ST}. The Rankin--Selberg logarithmic derivative has
nonnegative coefficients, with prime coefficient
$|c_\pi(p)|^2\log p$ at our primes. Hence
\[
 \begin{aligned}
 \frac{\log P}{P}\sum_{p\in\mathcal P_j}|c_\pi(p)|^2
 &\ll \sum_{p\in\mathcal P_j}
        \frac{|c_\pi(p)|^2\log p}{p^\sigma}\\
 &\le -\frac{L'}{L}(\sigma,\pi'\times\widetilde{\pi'})\\
 &\ll \log P+\log\mathcal C(\pi')+1 .
 \end{aligned}
\]
Here $p^\sigma\ll P$ on the interval. In the last step the
rank of the lift is fixed and the conductor of
$\pi'\times\widetilde{\pi'}$ is at most $\mathcal C(\pi')^6$
by \cite[Lemma 2.1]{ST}. By \eqref{eq:3},
\[
 \frac{1}{|\mathcal P_j|}\sum_{p\in\mathcal P_j}|c_\pi(p)|^2
 \ll \frac{P}{|\mathcal P_j|\log P}
      \big(\log P+\log\mathcal C(\pi')+1\big)
 \ll \log\big(D(2+\lambda_\pi)\big).
\]
The bounded traces in the dihedral and continuous spectra give the
same inequality. Using
$|h_\pi(p)|^2\le 2P^{-2}(|c_\pi(p)|^2+P^{-2})$, we obtain in all cases
\[
 \frac1{|\mathcal P_j|}\sum_{p\in\mathcal P_j}|h_\pi(p)|^2
 \ll P^{-2}\log(D(2+\lambda_\pi)).
\]
For clarity, let $\mathbb E_p$ denote the uniform average on the
current set $\mathcal P_j$. At a simultaneous pair of noncharacter
constituents $(\pi_1,\pi_2)$ we first bound
\[
 \begin{aligned}
 \left|\mathbb E_p\varepsilon_p h_{\pi_1}(p)h_{\pi_2}(p)\right|
 &\le \mathbb E_p |h_{\pi_1}(p)h_{\pi_2}(p)|\\
 &\le\prod_{i=1}^2\big(\mathbb E_p|h_{\pi_i}(p)|^2\big)^{1/2}\\
 &\ll P^{-2}\log\big(D(2+\lambda_{\pi_1}+\lambda_{\pi_2})\big).
 \end{aligned}
\]
For $k=1$ the character projection vanishes off its character
subspace and is the identity there. The remaining multiplier is
bounded by $(\mathbb E_p|h_\pi(p)|^2)^{1/2}$, which is
$\ll P^{-1}\sqrt{\log(D(2+\lambda_\pi))}$. A character factor
in a position occupied by $H_p$ gives zero. These estimates hold for
every permitted choice of the signs before taking any supremum in
the spectrum.
For each $\lambda\ge0$,
\[
 e^{-D^{-4}\lambda}\log(D(2+\lambda))\ll \log D
\]
since, for $\lambda=D^4 u$ and $D\ge2$, the left side is at most
$5e^{-u}\log D+e^{-u}\log(2+u)$. Taking $\lambda$ equal to the
sum of the two Laplace eigenvalues bounds the smoothed multiplier
uniformly. Taking the essential supremum on the product spectrum
and using $P^{-1}=e^{-L/2}$ proves \eqref{eq:6} by Plancherel,
including the continuous spectrum when present.
\end{proof}

\subsection{The moment recurrence}
Fix $F$ and try $p$ as the next prime. Write $z=(x,y)$ and
$zb=(xb,yb)$. Splitting the sign sum at its last coordinate gives
\[
 C_{j+1,F}(z)=\tfrac12\bigl(C_{j,F}(zb^{-1})+C_{j,F}(zb)\bigr).
\]
Since $t$ is even, the term of indices $i,\ell=t-i$ in the expansion of the
moment involves
\[
 \int C_{j,F}(zb^{-1})^i C_{j,F}(zb)^\ell\,d\mu^2(z)
   =\int C_{j,F}(z)^i C_{j,F}(zb^2)^\ell\,d\mu^2(z).
\]
Make this change of variables on $\XX^2$, where right translation
by $b$ is defined. The two coordinates have product Haar measure.
As $C_{j,F}$ is $K_p$-invariant in each variable, we may insert
the projection $P_{K_p}$ on either side of $R(b^2)$ independently
in the two variables. Each compression is $T_p$. We obtain
\[
 a_{j+1}(t)=2^{-t}\sum_{i=0}^t \binom{t}{i}
 \pair{C_{j,F}^i}{(T_p\otimes T_p)C_{j,F}^\ell} .\tag{7}\label{eq:7}
\]
Thus the common sign in the original average leads to two
independent Hecke operators in the recurrence. Both have Cartan
distance two, which accounts for the symmetric square in
Lemma~\ref{lem:signed}.

In either variable $C_{j,F}$ is annihilated by $\Pi$. Indeed,
$F(xb_\sigma)$ is orthogonal to each character $\chi$ since changing
variables multiplies its pairing with $\chi$ by a constant of modulus
one. Higher powers of $C_{j,F}$ need not have this property.

\subsection{Choosing the next prime}
For $0<i<t$ put $\ell=t-i$, $a=a_j(t)$ and $d_i=2\min(i,\ell)/t$.
Expand
\[
 T_p\otimes T_p
 =\Pi\otimes\Pi+H_p\otimes\Pi+\Pi\otimes H_p+H_p\otimes H_p .
\]
Let $T_*=2\lfloor L^5/2\rfloor$.

\begin{lemma}[Simultaneous choice of a prime]\label{lem:oneprime}
For every list of $j<r$ distinct primes from $\mathcal P_0$, there is a prime
$p\in\mathcal P_j$ such that
\[
 |\pair{C_{j,F}^i}{S_{k,p} C_{j,F}^\ell}|
 \le L^{30}a\exp(-kL d_i/2)+D^{-3}.\tag{8}\label{eq:8}
\]
This holds simultaneously for $F=F_1,F_2$, every even
$2\le t\le T_*$, all $0<i<t$ with $\ell=t-i$, and each of the
three choices of $S_{k,p}$. Here $a=a_{j,F}(t)$.
\end{lemma}
\begin{proof}
\emph{One pairing.}
Fix just one tuple $\beta=(F,t,i,S)$ in that list, with $S$ indicating
the positions of the factors. For this tuple set
\[
 b_{\beta,p}=\pair{C_{j,F}^i}{W S_{k,p}C_{j,F}^\ell},\qquad
 \varepsilon_{\beta,p}=
 \begin{cases}
 b_{\beta,p}/|b_{\beta,p}|& b_{\beta,p}\ne0,\\
 0& b_{\beta,p}=0 .
 \end{cases}
\]
These numbers are real because the test functions are real and
$W,T_p,\Pi$ preserve real functions. In particular, if
$\mathcal A_\beta=\mathbb E_p\varepsilon_{\beta,p}W S_{k,p}$, then
\[
 \mathbb E_p |b_{\beta,p}|
 =\pair{C_{j,F}^i}{\mathcal A_\beta C_{j,F}^\ell}.
\]
Different tuples may give different signs at the very same prime.
Estimate \eqref{eq:6} applies to each of these signed averages.

Both endpoint norms of $\mathcal A_\beta$ are at most $2^k$ by the
triangle inequality, the contraction property of $W$ and Fubini
applied to the two tensor factors successively. Write $q=t/\ell$
and $q'=t/i$. For $1<q\le2$ and $2\le q<\infty$ respectively the
interpolation parameters $\theta$ at $L^2$ solve
\[
 \frac1q=1-\theta+\frac{\theta}{2}\quad\text{and}\quad
 \frac1q=\frac{\theta}{2}.
\]
The first gives $\theta=2i/t$ and the second gives $\theta=2\ell/t$.
Thus $\theta=d_i$ in both cases. Interpolation between \eqref{eq:6} and the
appropriate endpoint yields
\[
 \|\mathcal A_\beta\|_{q\to q}
 \le(2^k)^{1-d_i}\big(C\log D\,e^{-kL/2}\big)^{d_i}
 \ll(\log D)e^{-kLd_i/2}.
\]
The implied constant is independent of $q$. Since
$\|C_{j,F}^i\|_{q'}=a^{i/t}$ and $\|C_{j,F}^\ell\|_q=a^{\ell/t}$,
H\"older's inequality gives
\[
 \mathbb E_p|b_{\beta,p}|
 \ll a(\log D)\exp(-kLd_i/2).
\]

\smallskip\noindent\emph{All pairings.}
For $a>0$, let $\mathcal E_\beta$ consist of the primes at which
$|b_{\beta,p}|>L^{30}a\exp(-kLd_i/2)$. If $a=0$ then $C_{j,F}=0$
almost everywhere and we put $\mathcal E_\beta=\varnothing$.
Markov's inequality gives
$|\mathcal E_\beta|/|\mathcal P_j|\ll(\log D)L^{-30}$. The number
of tuples is at most
$2\cdot3\sum_{2\le t\le T_*,\ t\ {\rm even}}(t-1)\ll T_*^2$.
Consequently
\[
 \frac{|\bigcup_\beta\mathcal E_\beta|}{|\mathcal P_j|}
 \ll T_*^2(\log D)L^{-30}
 \ll L^{10}L^{10}L^{-30}=L^{-10}.
\]
In the last inequality we used $\log D=(L/2)^{10}$. Choose a single
$p$ outside the union. This choice works for every smoothed pairing.

\smallskip\noindent\emph{Removing the smoothing.}
For the selected prime, removing $W$ alters any pairing by at most
\[
 \|C_{j,F}^i\|_2\|S_{k,p}\|_{2\to2}\|(1-W)C_{j,F}^\ell\|_2
 \le D^{-4}\|\mathcal D C_{j,F}^\ell\|_2\ll_F D^{-4}t^2 .
\]
The first inequality uses the spectral theorem and $1-e^{-u}\le u$
for $u\ge0$. Every finite translation commutes with archimedean
differentiation. Thus $C_{j,F}$ and its first two derivatives are uniformly
bounded independently of the preceding primes, and the chain rule
gives the last estimate since $|C_{j,F}|\le1$. More explicitly, for
$\ell\ge2$ the nonnegative Laplacian satisfies
\[
 \mathcal D(C_{j,F}^\ell)
 =\ell C_{j,F}^{\ell-1}\mathcal D C_{j,F}
 -\ell(\ell-1)C_{j,F}^{\ell-2}|\nabla C_{j,F}|^2 .
\]
For $\ell=1$ only the first term remains. Since $t^2\le L^{10}$
and $D^{-1}L^{10}\to0$, the resulting cost is at most $D^{-3}$ for
all the tuples once $D$ is large enough. This proves \eqref{eq:8}.
\end{proof}

Set $p_{j+1}=p$ and form the two functions at level $U^{[j+1]}$.
The exceptional sets in this step depend only on the primes already
chosen. At the next step we recompute them for this one extended
list. Lemma~\ref{lem:oneprime} thus applies successively for
$j=0,\ldots,r-1$. For the
tails of the recurrence we retain the elementary bound
\[
 |\pair{C_{j,F}^i}{S_{k,p} C_{j,F}^\ell}|
 \le 2^k\|C_{j,F}^i\|_{t/i}\|C_{j,F}^\ell\|_{t/\ell}=2^k a,
\]
by the endpoint norms, interpolation and H\"older's inequality.

\subsection{A conditional moment}
Near $i=t/2$ two copies of $H_p$ save almost $e^{-L}$ in \eqref{eq:8}, while
a single copy only saves its square root. For the latter terms the
projection in the other coordinate supplies the following estimate.
\begin{lemma}\label{lem:cond}
For even $v\ge2$ let $m_v(x)=\int C_{j,F}(x,y)^v\,d\mu(y)$. Then
\[
 0\le m_v(x)\le a_j(v)^{1/2},\qquad
 \|m_v\|_2\le a_j(v)^{3/4} .\tag{9}\label{eq:9}
\]
\end{lemma}
\begin{proof}
Write $\Sigma_j=\{\pm1\}^j$ and average uniformly over
$\Sigma_j^v$, allowing repetitions. Expanding the $v$ factors gives
\[
 C_{j,F}(x,y)^v=2^{-jv}
 \sum_{\sigma_1,\ldots,\sigma_v\in\Sigma_j}
      \prod_{k=1}^v F(xb_{\sigma_k})\,\prod_{k=1}^v F(yb_{\sigma_k}).
\]
The very same tuple occurs on the two sides. This is why integration
in both variables will produce a square.
For a tuple $\boldsymbol\sigma$ of $v$ sign vectors let
$P_{\boldsymbol\sigma}(x)=\prod_{k=1}^v F(xb_{\sigma_k})$. Expanding before
integration gives
\[
 m_v(x)=\av_{\boldsymbol\sigma}P_{\boldsymbol\sigma}(x)\int P_{\boldsymbol\sigma},
 \qquad a_j(v)=\av_{\boldsymbol\sigma}\left(\int P_{\boldsymbol\sigma}\right)^2 .
\]
Cauchy--Schwarz in the tuple gives
\[
 |m_v(x)|^2\le
 \av_{\boldsymbol\sigma}|P_{\boldsymbol\sigma}(x)|^2
 \cdot a_j(v)\le a_j(v).
\]
Since $v$ is even, $m_v$ is nonnegative. Its integral is $a_j(v)$, so
\[
 \|m_v\|_2^2\le \|m_v\|_\infty\|m_v\|_1
 \le a_j(v)^{1/2}a_j(v)=a_j(v)^{3/2}.
\]
Taking the square root proves \eqref{eq:9}.
\end{proof}

We now estimate each projection in \eqref{eq:7}. For $i,\ell\ge2$ set
\[
 i_*=2\lfloor i/2\rfloor,\qquad
 \ell_*=2\lfloor\ell/2\rfloor,\qquad B_i=a_j(i_*)a_j(\ell_*).
\]
Rounding down to an even exponent enlarges the absolute power since
$|C_{j,F}|\le1$. Write $J$ for the number of norm components. The projection
$\Pi$ expands as a sum over $J$ orthonormal characters of modulus one.
For a pair of characters the coefficient of $C_{j,F}^i$ in absolute value
is at most $a_j(i_*)$. It follows that
\[
 |\pair{C_{j,F}^i}{(\Pi\otimes\Pi)C_{j,F}^\ell}|\le J^2 B_i .
\]
For a single character define
$g_{i,\chi}(x)=\int C_{j,F}(x,y)^i\overline{\chi(y)}\,d\mu(y)$.
We have $|g_{i,\chi}|\le m_{i_*}$, so by \eqref{eq:9},
\[
 \begin{aligned}
 |\pair{C_{j,F}^i}{(H_p\otimes\Pi)C_{j,F}^\ell}|
 &\le\sum_\chi|\pair{g_{i,\chi}}{H_p g_{\ell,\chi}}|\\
 &\le J\|m_{i_*}\|_2\|m_{\ell_*}\|_2
 \le J B_i^{3/4}.
 \end{aligned}
\]
Exchanging the variables treats $\Pi\otimes H_p$. If $i=1$ or
$\ell=1$ every term containing a projection vanishes. For $i=0,t$
the original probability operator preserves constants and integrals,
giving a combined contribution $2^{1-t}a$.

Set $w_i=2^{-t}\binom ti$. Combining \eqref{eq:7} and \eqref{eq:8}, and using
$\sum_i w_i=1$ to sum the additive remainders, gives
\[
 \begin{aligned}
 a_{j+1}(t)\le{}&2^{1-t}a+J^2\sum_{i=2}^{t-2}w_i B_i\\
 &+2\sum_{i=2}^{t-2} w_i
          \min\{2a,L^{30}a e^{-Ld_i/2},J B_i^{3/4}\}\\
 &+a\sum_{i=1}^{t-1}w_i \min\{4,L^{30}e^{-Ld_i}\}+3D^{-3}.
 \end{aligned}
\]
Empty sums are zero. To account for the last summand, if $X$ is
bounded by $u$, $v+\delta$ and $w$, then
$X\le\min(u,v,w)+\delta$ for $\delta\ge0$. Apply this with
$\delta=D^{-3}$ separately to each of the two single projections and
the term with two copies of $H_p$, before summing the weights $w_i$.
There is no factor $t$ in the remainder. In the third term the last
bound uses two lower moments. The induction will use this bound in the middle of the binomial
distribution at high orders.
\subsection{Induction on the number of primes}
The maximum order needs to satisfy two opposed requirements. To average the
factor in \eqref{eq:8} near $i=t/2$ we need orders well above $L$. In the final
application of Markov's inequality an order comparable to $\log M$ could
consume the saving. Since $\log M\asymp L^{10}$ we can use $L^5$.
The choice of the exponent $1/4$ can be seen at the central index $i=t/2$.
Ignoring rounding, in the range where $e_t$ grows like $t^{1/4}$ the
conditional moment estimate gives an exponent
$(3/4)\cdot2\cdot2^{-1/4}e_t>e_t$. We verify the strict inequality on a
whole interval of indices below.

Fix $0<\eta<1/10$ and put
\[
 \begin{aligned}
 T_*&=2\lfloor L^5/2\rfloor,& e_t&=\min(1-\eta,(t/L^5)^{1/4}),\\
 j_0&=\lceil10L^3\rceil,& R_j&=L^3+(j-j_0)L .
 \end{aligned}
\]
\begin{lemma}\label{lem:ind}
For sufficiently large $D$, all $j_0\le j\le r$ and all even $2\le t\le T_*$ satisfy
$a_j(t)\le\exp(-R_j e_t)$.
\end{lemma}
Two elementary binomial estimates will be used. If $\Pr(I=i)=w_i$, then
\[
 \av e^{u(I-t/2)}
    =e^{-ut/2}\left(\frac{1+e^u}{2}\right)^t
    =\cosh(u/2)^t\le e^{tu^2/8}.
\]
The last inequality follows by integrating $\tanh x\le x$ for $x\ge0$
and using evenness. Taking $u=1$ and $u=-1$ on the two tails gives
\[
 \sum_{|i-t/2|\ge t/4}w_i\le 2e^{-t/4+t/8}=2e^{-t/8}.
\]
We will also use $\sum_i w_i e^{-ui}=((1+e^{-u})/2)^t$ for $u\ge0$.
\begin{proof}
\emph{Initial moments.} At $t=2$ the weights in \eqref{eq:7} are $1/4,1/2,1/4$.
Only $H_p\otimes H_p$ survives in the middle term. Using \eqref{eq:8} for $d_1=1$ gives
\[
 a_{j+1}(2)\le\tfrac12(1+L^{30} e^{-L})a_j(2)+D^{-3}.
\]
Here $a_0(2)=(\int F^2\,d\mu)^2\le1$. For
$c_L=(1+L^{30}e^{-L})/2$ we eventually have $c_L\le2/3$. Thus
\[
 a_j(2)\le c_L^j a_0(2)+D^{-3}\sum_{i=0}^{j-1}c_L^i
 \le c_L^j+3D^{-3}.
\]
At $j_0$ we have
$\log c_L^{j_0}=-j_0\log2+O(j_0L^{30}e^{-L})$
and $3D^{-3}=3\exp(-3(L/2)^{10})$. The upper bound is
$\exp(-(10\log 2+o(1))L^3)$, which is at most $\exp(-L^3)$ for large $D$.
Since $|C_{j,F}|\le1$ and $e_t\le1$, this starts the induction for every order.
We now compare each part of \eqref{eq:7} with
\[
 Q_{j,t}=\exp(-(R_j+L)e_t),\qquad
 a_j(t)/Q_{j,t}\le \exp(Le_t)
\]
under the induction hypothesis. Since $R_j+L\le rL+L^3\le
(\log D)/2+L^3$, we have $Q_{j,t}\ge D^{-1}$. The additive
remainder divided by $Q_{j,t}$ is at most $3D^{-2}$ throughout.

\smallskip\noindent\emph{Two character projections.}
The two exponents in $B_i$ may have been rounded down. Take $2\le i\le\ell$.
If $i$ is even, $t-\ell_*=i=i_*$. If $i$ is odd, so is $\ell$, and
$t-\ell_*=i+1\le2(i-1)=2i_*$ since $i\ge3$.
In either case $\ell_*\ge i_*$. Extend $e_x$ by the same formula to all
real $x\ge0$. It is increasing up to a constant plateau and concave.
Thus for a fixed increment $2i_*$ its increase is largest at the smallest
allowed starting point $i_*$. Since cutting off the fourth root can only
reduce $e_{3x}/e_x$ for $x>0$, we obtain
\[
  e_t-e_{\ell_*}\le e_{\ell_*+2i_*}-e_{\ell_*}
 \le e_{3i_*}-e_{i_*}\le (3^{1/4}-1)e_{i_*} .
\]
Subtracting $e_t$ from the sum of the two lower exponents now gives
\[
 e_{i_*}+e_{\ell_*}-e_t\ge (2-3^{1/4})e_{i_*}\ge\tfrac12 e_2 .
\]
Apply the induction hypothesis separately to $a_j(i_*)$ and $a_j(\ell_*)$.
Since the weights sum to one and the bound is symmetric in $i,\ell$,
\[
 \frac{J^2}{Q_{j,t}}\sum_{i=2}^{t-2}w_i B_i
 \le J^2\exp(Le_t-R_j e_2/2)
 \ll \exp(L-2^{-3/4}L^{7/4})=o(1).
\]
Here $R_j\ge L^3$ and $e_2=2^{1/4}L^{-5/4}$ for large $L$.
This deals with the first interior sum at every order.

\smallskip\noindent\emph{Orders at most $L^{11/10}$.}
For $2\le t\le\log L$ every interior index has $d_i\ge 2/t$.
Use just \eqref{eq:8} for the terms containing $H_p$. Including the endpoints,
the ratio of the remaining terms to $Q_{j,t}$ is at most
\[
 e^{Le_t}(2^{1-t}+O(L^{30}e^{-L/t}))\le\tfrac12+o(1),
\]
since $Le_t\le(\log L/L)^{1/4}$ and $L/t\ge L/\log L$.
Indeed $2^{1-t}\le1/2$ and the logarithm of the second summand,
before multiplication by $e^{Le_t}$, is at most
$30\log L-L/\log L+O(1)$, which tends to $-\infty$.

For $\log L<t\le L^{11/10}$ split at $t/4$ and $3t/4$. In the middle
$d_i\ge1/2$, so even the weaker bound with one $H_p$ saves $e^{-L/4}$.
Outside this interval use $O(a)$ and the tail estimate above, with the
endpoints included. To compare these terms with $Q_{j,t}$ observe that
\[
 \frac{Le_t}{t}\le L^{-1/4}t^{-3/4},
 \qquad \frac{Le_t}{L}\le L^{-39/40}\quad(t\le L^{11/10}).
\]
Thus $e^{Le_t}(L^{30}e^{-L/4}+2e^{-t/8})=o(1)$ in this range.

\smallskip\noindent\emph{Higher orders.}
Suppose now that $L^{11/10}<t\le T_*$. For the two copies of $H_p$ the binomial
average in \eqref{eq:8} is controlled by
\[
 \begin{aligned}
 2^{-t}\sum_{i=0}^t \binom{t}{i}e^{-2L\min(i,t-i)/t}
 &\le 2\left(\frac{1+e^{-2L/t}}2\right)^t\\
 &\le 2e^{-L+L^2/(2t)} .
 \end{aligned}
\]
Here symmetry allows us to sum twice over $i\le t/2$ and then extend
the sum to all $i$. The binomial theorem gives the first bound. For the second
write $(1+e^{-2L/t})/2=e^{-L/t}\cosh(L/t)$ and use
$\cosh x\le e^{x^2/2}$. After division by $Q_{j,t}$ this part is
$O(L^{30}\exp(-\eta L+L^2/(2t)))=o(1)$.

For one copy of $H_p$ outside the central interval, and for the endpoints,
the ratio is $\ll e^{Le_t-t/8}\le e^{L-L^{11/10}/8}=o(1)$.
Inside the interval suppose $i\le\ell$. The rounded indices satisfy
$i_*\ge t/4-1$ and $\ell_*\ge t/2-1$. Since
\[
 \frac{e_x}{x^{1/4}}=
 \min\{(1-\eta)x^{-1/4},L^{-5/4}\}
\]
is nonincreasing, $e_x/e_t\ge(x/t)^{1/4}$ for $0<x\le t$. This gives
\[
 \frac34(e_{i_*}+e_{\ell_*})\ge
 \frac34\left((1/4-1/t)^{1/4}+(1/2-1/t)^{1/4}\right)e_t
 \ge 1.1 e_t .
\]
The limiting coefficient is
$\frac34(2^{-1/2}+2^{-1/4})>1.16$. The rounding loss therefore leaves
the displayed bound for every sufficiently large $t$.
Use the last bound in the minimum to get
\[
  B_i^{3/4}\le
  \exp\bigl(-\tfrac34R_j(e_{i_*}+e_{\ell_*})\bigr)
  \le \exp(-1.1R_j e_t).
\]
The two single projections together, after summing their binomial weights
and dividing by $Q_{j,t}$, are thus bounded by a constant times
\[
 \exp\bigl(-(0.1R_j-L)e_t\bigr)=o(1),
\]
because $R_j\ge L^3$ and $e_t\gg L^{-1}$ in this range.
All of the bounds were uniform for $j_0\le j<r$. Adding the ratios gives
at most $1/2+o(1)$ at the lowest orders and $o(1)$ at the others. Thus
$a_{j+1}(t)\le Q_{j,t}$ simultaneously for all the orders. The inequality
is closed at each step, so no factor depending on the number of steps
accumulates.
\end{proof}

\begin{proof}[Proof of Proposition~\ref{prop:haar}]
For even $t=T_*$ and $k=1,2$, write
$J_k(\boldsymbol\sigma)=\int\prod_{\ell=1}^t F_k(xb_{\sigma_\ell})\,d\mu(x)$.
Expanding as in Lemma~\ref{lem:cond} gives
\[
 \begin{aligned}
 \int |C_r(F_1,F_2)|^t\,d\mu^2
    &=\av_{\boldsymbol\sigma} J_1(\boldsymbol\sigma)J_2(\boldsymbol\sigma),\\
 \int |C_r(F_k,F_k)|^t\,d\mu^2
    &=\av_{\boldsymbol\sigma} J_k(\boldsymbol\sigma)^2 .
 \end{aligned}
\]
Here both $J_1$ and $J_2$ use the same maps
$\sigma\mapsto b_\sigma$. Had we chosen the primes separately for
the two tests, the two self-moments would give no such expansion
of the mixed moment of our joint average. Cauchy--Schwarz on the
common tuple space gives
\[
 \int |C_r(F_1,F_2)|^t\,d\mu^2
 \le \prod_{k=1}^2\left(\int |C_r(F_k,F_k)|^t\,d\mu^2\right)^{1/2}.
\]
To convert the exponent back to the level, note that
\[
 R_r=rL+L^3-j_0 L=rL+O(L^4),\quad
 \log M=rL+O(r),\quad r\asymp L^9.
\]
Consequently $R_r/\log M=1+O(L^{-1})$ and
$T_*/\log M=O(L^{-5})$. Since $T_*/L^5\to1$, the cap in $e_{T_*}$
is attained for each fixed $\eta>0$ once $D$ is large.
 Choose
$\eta<\min(1/10,\epsilon/2)$. Applying the induction to both factors and then Markov's inequality gives
\[
 \mu^2\{|C_r|>\tau\}\le \tau^{-T_*}e^{-(1-\eta)R_r}
   =M^{-1+\eta+o(1)} .
\]
The threshold is held fixed here. The choices of $p$ in \eqref{eq:8} were
made before introducing $\eta$ and did not involve $\tau$. Only the
point from which the induction is valid depends on $\eta$. Thus \eqref{eq:I}
holds with the same prime sequence for the two tests and for each
fixed choice of the two positive parameters.
\end{proof}

\section{Pairs of embeddings and their multiplicities}\label{sec:gram}
Proposition~\ref{prop:haar} bounds the Haar measure of an
exceptional set. To estimate how much of the packet it contains,
we need to know how often two indices can give the same finite
cosets. In this section and the next two, fix \emph{any} list of
$r$ distinct primes from $\mathcal P_0$. The bounds will be uniform
in the list, so they will apply to the primes chosen in
Section~\ref{sec:mom}.

Fix a compact subset $\Omega\subset Y_K$ and retain those $t\in H$
for which both coarse points lie in $\Omega$. We keep the original
denominator $h$. Each retained index will have a label $D_t$ defined
in Section~\ref{sec:embedding}.
If $N_c$ indices have label $c$ and $\rho(c)=N_c/h$, the number of
ordered pairs with equal labels is $\sum_c N_c^2=h^2\sum_c\rho(c)^2$.
We call these pairs collisions. Our goal is
\[
 \sum_c\rho(c)^2\ll_{\Omega,B} D^{-1/2+o(1)}\tag{II}\label{eq:II}
\]
or equivalently an upper bound $D^{1/2+o(1)}$ for the number of collisions. We follow
the reduction to a hypersurface in \cite[Section 5.2]{KWY}. Two different congruences
enter. One reflects the multiplicity of a point on the hypersurface and the other
comes from the fine level of the average.

\subsection{From an index to an embedding}\label{sec:embedding}
Write $B^\times(\Q)^+$ for the group of rational points of positive
reduced norm, and $G(\R)^+$ for its real counterpart modulo scalars.
Take $g_\infty$ of positive reduced norm. In the indefinite case this
can always be arranged by simultaneous rational conjugation of the
embedding and left translation of $g$ by a negative-norm element,
which exists by real approximation. Let $h_i$ represent the finite set
\[
 B^\times(\Q)^+\backslash B^\times(\A_f)/\widehat\OO^\times.
\]
These representatives also work projectively since
$\A_f^\times=\Q^\times\widehat\Z^\times$. Over $h_i$ the real quotient
has the form $\Gamma_i\backslash G(\R)^+/\Kt$, where $\Gamma_i$ is the
projective image of $B^\times(\Q)^+\cap h_i\widehat\OO^\times h_i^{-1}$.
Choose a compact set $W\subset G(\R)^+$ whose image covers the part of
$\Omega$ in every such quotient. This is possible by a finite cover by
images of relatively compact open subsets.

Fix a lift of $g_f$. For each retained index choose decompositions
\[
 t g_f=\alpha_t h_i k_t,\qquad ts g_f=\beta_t h_j l_t
\]
with $\alpha_t,\beta_t\in B^\times(\Q)^+$ and
$k_t,l_t\in\widehat\OO^\times$ such that the projective real elements
$\alpha_t^{-1}g_\infty,\beta_t^{-1}g_\infty$ lie in $W\Kt$.
Indeed, each decomposition can be adjusted independently on the
right of its rational factor by the corresponding arithmetic group.
Enlarge $W$ by $\Kt$ on the right. Using the projective images of the
finite units, define
\[
 D_t=(i,j,k_tK^{[r]},l_tK^{[r]}).
\]
No further quotient by $\Gamma_i$ or $\Gamma_j$ is taken. The choice of
lifts is fixed once for each index. Thus in a collision
$k_t^{-1}k_{t'}$ and $l_t^{-1}l_{t'}$ map into $K^{[r]}$. All implied
constants in the count may depend on $B$ and $W$.

Set $N_i=\prod_p p^{v_p(\nr h_{i,p})}$ and define
\[
 L_{ij}=B\cap h_i\widehat\OO h_j^{-1},\quad
 Q_{ij}(x)=\frac{N_j}{N_i}\nr(x),\quad
 U_t(v)=\alpha_t^{-1}v\beta_t \quad (v\in E)
\]
for these coarse classes. The lattice $L_{ij}$ is independent of
$D$ and need not be an order when $i\ne j$. On
$x=h_{i,p}zh_{j,p}^{-1}$ the form $Q_{ij}$ is $\nr(z)$ times a fixed $p$-adic unit.
It is integral, of signature $(4,0)$ or $(2,2)$ according as $B$ is
definite or indefinite.

\begin{lemma}\label{lem:embed}
For fixed $i,j$ the maps $U_t$ are distinct isometric embeddings of $(I,q)$ into
$(L_{ij},Q_{ij})$ with saturated image. The number of ordered pairs with the same
rational image plane is $O_B(h)$.
\end{lemma}
\begin{proof}
The two equations for the representatives imply
$h_i^{-1}\alpha_t^{-1}=k_tg_f^{-1}t^{-1}$ and
$\beta_t h_j=tsg_f l_t^{-1}$. Since $t^{-1}vt=v$, multiplication gives
\[
 h_i^{-1}U_t(v)h_j=k_t(g_f^{-1}v s g_f)l_t^{-1} .\tag{10}\label{eq:10}
\]
At $p$, the two outside factors are units of $\OO_p$. Thus
\[
 U_t(v)\in (L_{ij})_p
 \iff g_p^{-1}vs_pg_p\in\OO_p
 \iff vs_p\in\cR_p
 \iff v\in I_p .
\]
Intersecting over the finite primes gives $U_t(E)\cap L_{ij}=U_t(I)$.
This is precisely saturation.

For the metric, take reduced norms in the two representative equations
and subtract their valuations. The contribution of $t$ and $g_f$ cancels.
For every $p$,
\[
 \begin{aligned}
 v_p\left(\frac{\nr(\beta_t)}{\nr(\alpha_t)}\right)
 &=v_p(\NN_{E_p/\Q_p}s_p)+v_p(N_i)-v_p(N_j)\\
 &=v_p\left(\frac{N_i}{N_jN}\right).
 \end{aligned}
\]
The quantities are positive rationals, hence equal. It follows that
\[
 Q_{ij}(U_t(v))
 =\frac{N_j}{N_i}\frac{\nr(\beta_t)}{\nr(\alpha_t)}\NN_{E/\Q}(v)
 =q(v).
\]

If $U_t=U_{t'}$, put $a=\alpha_{t'}\alpha_t^{-1}$ and
$b=\beta_{t'}\beta_t^{-1}$. Then $av=vb$ for every $v\in E$.
At $v=1$ we get $a=b$, and hence $a$ centralizes $E$. The centralizer
of a quadratic field in a quaternion algebra is the field itself, so
$a\in E^\times$. From $t'g_f=a\alpha_t h_i k_{t'}$ and
$t g_f=\alpha_t h_i k_t$ we have
\[
 a^{-1}t't^{-1}=t g_f k_t^{-1}k_{t'}g_f^{-1}t^{-1}.
\]
The left side commutes with $t$, so conjugating by $t^{-1}$ gives
\[
 t'/t\in E^\times(\widehat E^\times\cap g_f\widehat\OO^\times g_f^{-1})
       = E^\times\widehat{\cR}^{\,\times}.
\]
Thus $t=t'$ in $H$. If only the planes agree, saturation makes
$U_t^{-1}U_{t'}$ an integral isometry of $(I,q)$. For completeness,
a shortest vector can have at most six images. Indeed two distinct
shortest vectors of the same length have angle at least $\pi/3$, by
applying minimality to their difference. Once one image is fixed, at
most two real isometries are possible, distinguished by orientation.
This bounds the multiplicity by twelve and proves the assertion.
\end{proof}

\subsection{The Gram matrix}
Recall the reduced form and write
\[
 q=A u^2+B_0 u v+C v^2,\quad |B_0|\le A\le C,\qquad
 S=\begin{pmatrix} A&B_0/2\\B_0/2&C\end{pmatrix},\quad
 \Delta=\det S=D/4 .
\]
In a fixed basis of $L_{ij}$ denote the matrix of $Q_{ij}$ by $Q$ and the two $4$ by
$2$ matrices of the embeddings by $U,V$. In matrix calculations $U$ is unrelated
to the level subgroup. The four cross terms below are those of
\cite[(5.4)]{KWY}. Writing $x_0$ for the signed determinant of the four columns gives
\begin{equation}
 \begin{aligned}
 X&=U^t Q V=\begin{pmatrix}x_1&x_2\\x_3&x_4\end{pmatrix},\qquad
 x_0=\det[U\ V]\in\Z,\\
 \DetF(X)&=\det\begin{pmatrix}S& X\\X^t&S\end{pmatrix}
              =\det Q\cdot x_0^2 .
 \end{aligned}\tag{11}\label{eq:11}
\end{equation}
Indeed, with $D_{UV}=[U\ V]$ the block matrix is
$D_{UV}^t Q D_{UV}$. This proves the determinant identity even when
the columns are dependent. Polarizing the integral quadratic form gives
\[
 2X_{ab}=Q_{ij}(U_a+V_b)-Q_{ij}(U_a)-Q_{ij}(V_b)\in\Z,
\]
where $U_a,V_b$ denote columns and $X_{ab}$ denotes a matrix entry.
We need bounds on these entries that are uniform on the compact
truncation. In real coordinates
\[
 U_t(v)=(\alpha_t^{-1}g_\infty)
           (g_\infty^{-1}v g_\infty)(\beta_t^{-1}g_\infty)^{-1}.
\]
For $v\ne0$ its projective image belongs to the compact set
$W\Kt W^{-1}$. Normalization to $Q_{ij}$-value one therefore gives a
compact set of vectors, since the map to projective classes on this
level surface has just the two lifts differing by sign and is locally a
covering. In any fixed Euclidean coordinates this gives
$\|U_t(v)\|\ll\sqrt{q(v)}$. The same bound holds on the whole real
binary plane by homogeneity and continuity. Bounding the fixed bilinear
form in Euclidean norm and applying Hadamard's inequality to the four
columns gives, for some fixed $c_*\ge1$,
\[
 |x_1|\le c_* A,\quad |x_4|\le c_* C,\quad
 |x_2|,|x_3|\le c_*\sqrt{AC},\quad |x_0|\ll D .\tag{12}\label{eq:12}
\]
In particular $\lvert x_1\rvert$ can exceed $A$ in the indefinite case.
The image planes lie in a compact family of positive two-planes.
Indeed an orthonormal pair for the restricted form stays in a bounded set and
every limit pair still has Gram matrix $1_2$.
For distinct planes the four columns have rank three or four. Define
\[
 \HH=2\begin{pmatrix}S&X\\ X^t&S\end{pmatrix},\qquad
 g_2=\gcd\{\text{all minors of size two of }\HH\},\qquad
 d=\prod_p p^{\lfloor v_p(g_2)/2\rfloor}.
\]
The gcd includes the nonprincipal minors. The determinant of the first block gives
$d^2\mid g_2\mid D$. A large square part of $D$ can therefore affect the number of
embeddings even after all four cross terms have been specified.

\begin{proposition}\label{prop:fiber}
For fixed $i,j,X$ the number of ordered pairs of indices with distinct planes
realizing these data is
\[
 \ll_{\Omega,B} d\,D^{o(1)}. \tag{F}\label{eq:F}
\]
The same $d$ works in ranks three and four. The count in \eqref{eq:F} is
over the whole compact truncation for these $i,j,X$, with all finite
labels allowed.
\end{proposition}

We prove the analogue of the multiplicity estimate in \cite[Proposition 5.5 and
Appendix B]{KWY} directly for the maximal orders at hand. We will use a triple of
columns to bound the range of lattices and all four columns to bound their number.

\begin{proof}[Proof of Proposition~\ref{prop:fiber}]
Compare two realizations $[U_1\ V_1]$ and $[U_2\ V_2]$ of the
same Gram matrix, writing $U_a,V_a$ for the two embeddings in
realization $a$. For $a=1,2$ let $P_a$ be the positive two-plane
spanned by the columns of $U_a$. Its orthogonal complement is
positive definite in signature $(4,0)$ and negative definite in
signature $(2,2)$. The full column span is the orthogonal sum of
$P_a$ and a subspace of $P_a^\perp$, hence is nondegenerate. Thus
\[
 \ker[U_a\ V_a]
  =\ker\big([U_a\ V_a]^tQ[U_a\ V_a]\big)=\ker\HH .
\]
In fact, a vector in the middle kernel maps to a vector in the
column span that is orthogonal to that span. The two kernels agree
even in rank three. It follows that the map
\[
 [U_1\ V_1]v\longmapsto[U_2\ V_2]v
\]
is a well-defined rational isometry of the spans. In rank four it
is already an isometry of $B$. In rank three it extends to one by
Witt's extension theorem over $\Q$.

Fix a reference realization. For each realization choose an isometry
$\xi$ from the reference columns to its columns as above. We count
the lattices $\xi^{-1}L_{ij}$. If two choices satisfy
$\xi_1^{-1}L_{ij}=\xi_2^{-1}L_{ij}$, then
$\xi_2\xi_1^{-1}$ stabilizes $L_{ij}$ and maps the first positive plane
of one realization to the first positive plane of the other.
The real isometries with this last property lie in a fixed compact
set. Indeed the real orthogonal group acts transitively on positive
two-planes with compact stabilizer $\mathrm O(2)\times\mathrm O(2)$.
The compact family in \eqref{eq:12} admits a compact set of representatives
in the group, by local sections. Each isometry in question therefore
lies in a product of this compact set, the stabilizer, and the inverse
compact set. Only boundedly many integral isometries can occur by
discreteness. Lemma~\ref{lem:embed} shows that the images of the
columns already determine the pair of indices. Thus it suffices to
count the possible lattices $\xi^{-1}L_{ij}$.

\smallskip\noindent\emph{Reduction to maximal orders.}
Write $L=L_{ij}$ locally. At $p$ choose a generator $v_0$ of $I_p$ over $\cR_p$ and
put $u=U_t(v_0)$ for the fixed realization. Then $Q_{ij}(u)$ is a unit. Write
$\xi(u)=h_i z h_j^{-1}$ locally with $z\in\OO_p^\times$. We have
\[
 \psi(x)=\xi(u)^{-1}\xi(ux),\qquad
 u^{-1}\xi^{-1} L_p=\psi^{-1}(h_j\OO_p h_j^{-1}).
\]
The map $\psi$ is a norm isometry fixing one.
Indeed the common scaling of $Q_{ij}$ cancels in
$\nr(\xi(ux))/\nr(\xi(u))=\nr(x)$. The lattice identity follows from
$\xi(u)^{-1}L_p=h_jz^{-1}\OO_ph_j^{-1}=h_j\OO_ph_j^{-1}$.

We justify why this makes the pulled back lattice an order. Write
$\langle x,y\rangle=\tr(x\overline y)/2$ and let $B_p^0=1^\perp$.
For $x,y$ of trace zero, $\overline x=-x$ and
\[
 xy+yx=-2\langle x,y\rangle,\qquad
 xy=-\langle x,y\rangle\,1+x\times y,\qquad
 x\times y=(xy-yx)/2.
\]
The form $\langle x\times y,z\rangle$ on $B_p^0$ is alternating by the
cyclic identity for reduced trace. The restriction of $\psi$ to this
three-dimensional space is an isometry of determinant $\varepsilon=\pm1$.
Applying $\psi$ to the three arguments multiplies the alternating form by
$\varepsilon$. Nondegeneracy then gives
\[
 \psi(x)\times\psi(y)=\varepsilon\psi(x\times y).
\]
The displayed multiplication law shows that $\psi$ preserves products
for the positive sign and reverses them for the negative sign. The same
conclusion holds with scalar parts included, since $\psi(1)=1$.
Either way preimages preserve orders and inclusions, hence maximality.

In particular, every candidate $u^{-1}\xi^{-1}L_p$ is a maximal order
containing all four original columns multiplied on the left by $u^{-1}$.
The choice of $u$ was made before varying $\xi$. At a division place
the maximal order is unique.

\smallskip\noindent\emph{A bound for the index.}
Suppose $B_p=\Mat_2(\Q_p)$. Write the order for $\xi=1$ as $\mathcal
M_0=\End_{\Z_p}(\Lambda_0)$ and a candidate as $\mathcal M=\End_{\Z_p}(\Lambda)$,
with lattices taken up to homothety. Here is the elementary local
description. An order $\mathcal M$ stabilizes the lattice
$\mathcal M\Z_p^2$, so maximality forces it to equal the full endomorphism
ring of this lattice. If two lattices have the same endomorphism ring,
choose a basis of the first in which the second has elementary divisors
$p^b,p^c$. Stability under both off-diagonal matrix units gives $b\le c$
and $c\le b$. Thus the two lattices are homothetic.

Fix a triple globally, consisting of the first two columns and a column
of the second plane independent of them. If its Gram matrix is $G_3$, put
$J_3=4\det G_3$. To see that this is integral, write
\[
 4\det\begin{pmatrix}
 a&u/2&v/2\\ u/2&b&w/2\\ v/2&w/2&c
 \end{pmatrix}
 =4abc+uvw-aw^2-bv^2-cu^2 .
\]
All six entries $a,b,c,u,v,w$ used here are integers. The triple spans
a nondegenerate space by the preceding argument. Expanding its determinant
and applying \eqref{eq:12} gives $0<|J_3|\ll AC^2\ll D^2$. The same integer bounds the
local indices simultaneously at every split place.

Since $v_0$ is primitive in $I_p$, a $\mathrm{GL}_2(\Z_p)$ change on the first two
columns makes the first one $u$. After left multiplication by $u^{-1}$ write the
triple as $1,b,c$ and its reduced norm Gram matrix as $G'_3$. Then
\[
 \det G'_3=\eta^2 Q_{ij}(u)^{-3}\det G_3,\qquad \eta\in\Z_p^\times .
\]
To check the scaling, the change of the first two basis vectors
multiplies the determinant by $\eta^2$. In the new basis
$\nr(u^{-1}x)=Q_{ij}(x)/Q_{ij}(u)$, so each of the three rows gains
the scalar $Q_{ij}(u)^{-1}$.

Write $b=b_0+b'$ and $c=c_0+c'$ with pure parts $b',c'$ and put
$s'=\langle b',c'\rangle$. Subtracting the scalar parts leaves the
Gram determinant unchanged. Thus
\[
 \det G'_3=\det\begin{pmatrix}
 1&0&0\\0&\nr(b')&s'\\0&s'&\nr(c')
 \end{pmatrix}
 =\nr(b')\nr(c')-(s')^2 .
\]
The vector $v=b'c'+s'=b'\times c'$ is orthogonal to $1,b',c'$ by
alternation. The equality $b'c'=-s'+v$ and multiplicativity of the norm give
$\nr(v)=\nr(b')\nr(c')-(s')^2$. Finally
$bc=v+b_0c'+c_0b'+b_0c_0-s'$, so replacing $bc$ by $v$ gives
\[
 \det G(1,b,c,bc)=(\det G'_3)^2 .
\]
For the last identity, subtracting a linear combination of the first three
vectors from the fourth is a triangular change of determinant one. The
resulting Gram matrix has blocks $G'_3$ and $(\det G'_3)$.
These operations take place over $\Q_p$, so no integrality of pure parts at
$2$ is required.

Every candidate contains the lattice $L'=\Z_p\{1,b,c,bc\}$ since
it contains $1,b,c$ and is closed under multiplication. In the order of
matrix units $E_{11},E_{22},E_{12},E_{21}$ the Gram matrix of determinant is
\[
 \begin{pmatrix}0&1/2\\1/2&0\end{pmatrix}
 \oplus\begin{pmatrix}0&-1/2\\-1/2&0\end{pmatrix},
 \qquad \det G_{\mathcal M_0}=(-1/4)^2=1/16.
\]
Conjugation preserves determinant, so the same computation holds in
$\mathcal M_0$. If the inclusion of $L'$ has basis matrix $P_0$ in
$\mathcal M_0$, its Gram determinant is multiplied by $(\det P_0)^2$.
Thus writing $[\mathcal M_0:L']=p^\lambda$ gives
\[
 2\lambda=v_p\!\left(\frac{(\det G'_3)^2}{1/16}\right)
   =2v_p(4\det G'_3)=2v_p(J_3).
\]
In the last step both $\eta$ and $Q_{ij}(u)$ are units. The finite quotient
$\mathcal M_0/L'$ has order $p^\lambda$ and is killed by $p^\lambda$. In particular
\[
 p^\lambda\mathcal M_0\subset L'\subset\mathcal M,\qquad
 p^\lambda\Lambda_0\subset\Lambda\subset\Lambda_0. \tag{L}\label{eq:L}
\]
For the second chain scale $\Lambda$ so that it lies in $\Lambda_0$
and contains a primitive vector $v$ of $\Lambda_0$. Extend $v$ to a
basis. An endomorphism may send the first basis vector to any prescribed
vector, so $\mathcal M_0v=\Lambda_0$. In particular
\[
 p^\lambda\Lambda_0=p^\lambda\mathcal M_0 v
 \subset L'v\subset\mathcal M v\subseteq\Lambda .
\]
If $\lambda=0$ the two lattices are equal and only one order is possible.

\smallskip\noindent\emph{An order shared by all candidates.}
We return to all four columns. The index argument above need only be
continued at $p\mid J_3$. Write $w_1=1,w_2,w_3,w_4$ for the result of
the basis change and left multiplication just used. Each belongs to
every candidate, whether or not the fourth is in the rational span of
the first three. Write $\mathsf H$ for the doubled norm Gram matrix.
For some $C_p\in\mathrm{GL}_4(\Z_p)$ and $\epsilon_p\in\Z_p^\times$,
\[
 \mathsf H=\epsilon_p C_p^t\HH C_p .
\]
Indeed $C_p$ acts on the first two columns and $\epsilon_p=Q_{ij}(u)^{-1}$.
Taking exterior squares gives
\[
 \bigwedge\nolimits^2\mathsf H
 =\epsilon_p^2(\bigwedge\nolimits^2 C_p)^t
   (\bigwedge\nolimits^2\HH)(\bigwedge\nolimits^2 C_p).
\]
The entries of these exterior square matrices are precisely the minors
of size two. The outside matrices and their inverses are integral, so
the ideals generated by the entries on the two sides agree.

Put $\ell_i=\mathsf H_{1i}=\tr(w_i)$,
$P=2\mathsf H-\ell\ell^t$, $r=v_p(g_2)$ and
$t=\min_{i,j}v_p(P_{ij})$ locally. Since $\mathsf H_{11}=2$,
\[
 P_{ij}=\det\begin{pmatrix}2&\mathsf H_{1j}\\
                   \mathsf H_{i1}&\mathsf H_{ij}\end{pmatrix}.
\]
This yields $r\le t$. Conversely $2\mathsf H\equiv\ell\ell^t\bmod p^t$.
Every minor of size two of the latter matrix vanishes.
A minor of size two of $2\mathsf H$ is four times the corresponding
minor of $\mathsf H$. Taking a minor of the latter of valuation exactly $r$
shows that $p^t\mid 4p^r$ in $\Z_p$. Thus
\[
 r\le t\le r+2v_p(2).
\]
Put $q_*(w)=4\nr(w)-\tr(w)^2$. Then
\[
 q_*(w_i)=P_{ii},\qquad q_*(w_i+w_j)-q_*(w_i)-q_*(w_j)=2P_{ij}.
\]
Choose $i,j$ with $v_p(P_{ij})=t$. If all three values on the left had
valuation strictly above $t+v_p(2)$, the right side would as well. Thus
one of $w_i,w_j,w_i+w_j$ gives an element $w$ with
\[
 v_p(4\nr(w)-\tr(w)^2)\le t+v_p(2)\le r+3v_p(2).
\]
Here the sign of the discriminant is immaterial. The characteristic
polynomial of $w$ has discriminant $\tr(w)^2-4\nr(w)\ne0$.
Consequently $E'=\Q_p[w]$ is a quadratic \'etale algebra, possibly split.
Write $\OO_{E'}=\Z_p+\Z_p\theta$ and $w=x+y\theta$. The integrality
of $w$ follows from membership in the reference maximal order. Hence
$x,y\in\Z_p$ and $y\ne0$. The monic quadratic equation for $w$ shows
$\Z_p[w]=\Z_p+\Z_pw=\Z_p+p^a\OO_{E'}$ for $a=v_p(y)$. The basis
change from $(1,\theta)$ to $(1,w)$ has determinant $y$, so
\[
 2a+v_p(\disc\OO_{E'})
  =v_p\bigl(\tr(w)^2-4\nr(w)\bigr)
  \le r+3v_p(2).
\]
In particular $a\le\lfloor r/2\rfloor+2v_p(2)$. At odd primes the
right hand side is exactly $v_p(d)$, and at two the extra cost in $p^a$
is at most four. All candidates contain this same quadratic order.

Set $\Lambda'=\OO_{E'}\Lambda$, $\Lambda'_0=\OO_{E'}\Lambda_0$. By \eqref{eq:L} and stability
under $\Z_p[w]$,
\[
 p^\lambda\Lambda'_0\subset\Lambda'\subset\Lambda'_0,\qquad
 p^a\Lambda'\subset\Lambda\subset\Lambda'.
\]
The ambient space has rank one over $E'$, so $\Lambda'$ is a fractional
ideal. If $E'$ is a field, multiplication by $p$ changes its ideal exponent by
the ramification index, which is at most two. If $E'$ is split, choose bases
of the two axes in which $\Lambda'_0=\Z_p\oplus\Z_p$. The first inclusion
chain gives
\[
 \Lambda'=p^b\Z_p\oplus p^c\Z_p,\qquad 0\le b,c\le\lambda .
\]
Up to homothety only $b-c$ matters. In either case there are
$O(1+\lambda)$ choices. Fix a representative $\Lambda'$ of one of
these homothety classes and scale $\Lambda$ along with its saturation.
The elementary divisors of $\Lambda$ in $\Lambda'$ have exponents
$0\le b_1\le b_2\le a$. In fact $b_1=0$, since otherwise
$\Lambda\subset p\Lambda'$ would imply
$\Lambda'=\OO_{E'}\Lambda\subset p\Lambda'$. Write $j=b_2$.
For $j>0$ the image of $\Lambda$ modulo $p^j\Lambda'$ is
a free line generated by a primitive vector. Conversely the line determines
the lattice by inverse image. Dividing the number of primitive vectors by
the number of generators of each line gives
\[
 \#\mathbb P^1(\Z/p^j\Z)=\frac{p^{2j}-p^{2j-2}}{p^j-p^{j-1}}=(p+1)p^{j-1}.
\]
Including $j=0$ yields at most $1+\sum_{j=1}^a(p+1)p^{j-1}\le3p^a$
choices. Here we count homothety classes inside a fixed representative
of the saturated class, which suffices for the endomorphism orders.

The geometric sum just used is $1+(p+1)(p^a-1)/(p-1)$, bounded
by $3p^a$ even at $p=2$. The two local exponents play different roles. The index $\lambda$
restricts the saturated lattices and enters only polynomially. The exponent
$a$ controls the possible sublattices inside each saturation. Since
\[
 \prod_{p\mid J_3}(1+v_p(J_3))=\tau(|J_3|),\qquad
 \prod_{p\mid J_3}p^{a_p}\le
 4\prod_{p\mid J_3}p^{\lfloor v_p(g_2)/2\rfloor}\le4d,
\]
where $a_p$ denotes the local $a$, only the second count can produce a
power of $d$.
Multiplying $O((1+\lambda)p^a)$ over $p\mid J_3$ gives $\ll
C_*^{\omega(|J_3|)}\tau(|J_3|)d=dD^{o(1)}$, where $\tau$ is the divisor function.
Multiplication by $u$ recovers each local preimage, and these determine the global
lattice.
\end{proof}

\subsection{The congruence forced by multiplicity}
The factor $d$ in \eqref{eq:F} would be too costly if we summed it trivially. Its definition
forces the following restriction, in the spirit of \cite[Lemma 5.8]{KWY}. That lemma
assumes a nondegenerate Gram form. We retain all four columns also in rank three.

\begin{lemma}\label{lem:sign}
Put $n=d^2/\gcd(d^2,4)$. Then $n\mid D$, $d^2/4\le n\le d^2$, and
\[
 \quad 2X\equiv\epsilon_p\,2S\pmod {p^{v_p(n)}}\quad
       (p\mid n),\qquad \epsilon_p\in\{1,-1\}.\quad \tag{C}\label{eq:C}
\]
At each prime the same sign applies to all four entries.
\end{lemma}
\begin{proof}
Let $p^a\Vert d$ with $p$ odd. By primitivity choose a first vector with unit value
and make the same change of basis in both blocks. Thus $S_{11}$ is a unit. All minors
of size two of $G_*=\HH/2$ vanish modulo $p^{2a}$, so
\[
 (G_*)_{ij}\equiv (G_*)_{i1}(G_*)_{1j}/S_{11}\pmod{p^{2a}}.
\]
Put $c=X_{11}/S_{11}$. For local indices $1\le i,j\le2$, use the
pivot formula first in the lower right block, then in the upper right.
In the same modulus it gives
\[
 \begin{aligned}
 S_{11}&\equiv X_{11}^2/S_{11},&
 S_{1j}&\equiv X_{11} X_{1j}/S_{11}=cX_{1j},\\
 X_{ij}&\equiv S_{i1} X_{1j}/S_{11},&
 S_{ij}&\equiv S_{i1} S_{1j}/S_{11}.
 \end{aligned}
\]
Thus $c^2\equiv1$, $X_{1j}\equiv cS_{1j}$ and $X_{ij}\equiv cS_{ij}$.
Since $\gcd(c-1,c+1)$ divides two for an integral representative of $c$,
one of $c-1,c+1$ is divisible by the entire $p^{2a}$. Reversing the
simultaneous change of basis preserves $X\equiv\pm S$ and proves \eqref{eq:C}.

If $2^a\Vert d$ and $a\le1$, the factor of four removed from $d^2$
leaves no dyadic condition. For $a\ge2$, reduce a principal minor
$\HH_{ii}\HH_{jj}-\HH_{ij}^2$ modulo two. The diagonal and the minor
are even, so $\HH_{ij}$ is even. Division of the entire matrix by two
divides each minor by four. We may therefore pivot in $\HH/2$ with
modulus $2^{2a-2}$. As $B_0$ is even and the binary form primitive,
either $A$ or $C$ is odd. Interchange the two basis vectors if necessary.
The same four pivot equations give
\[
 X\equiv cS,\qquad c^2\equiv1\pmod{2^{2a-2}}.
\]
One of $c-1,c+1$ has valuation one. Thus $c\equiv\pm1\bmod 2^{2a-3}$, and doubling yields \eqref{eq:C}.
\end{proof}

Only the index in \eqref{eq:L} used a triple. Both \eqref{eq:F} and \eqref{eq:C} use $g_2$ for all four columns.
The examples in Appendix~\ref{app:local} explain this distinction and the factor at
two.

\subsection{The congruence forced by the label}
The mechanism of \cite[Lemma 5.3]{KWY} doubles the precision at each
auxiliary prime. Here we pass from $p$ to $p^2$.
Fix $p=p_i$ and write $D(v)=g_p^{-1}vs_pg_p$. This identifies $I_p$
with the diagonal integral matrices. Write
$D(v)=\operatorname{diag}(z_1,z_2)$, so that $q(v)$ is a fixed unit
times $z_1z_2$. By \eqref{eq:10}, after removing the outside units of the first
embedding, the two maps become
\[
 D(v),\qquad k_t^{-1}k_{t'} D(v) l_{t'}^{-1}l_t .
\]
In a collision the outside factors of the second expression are diagonal
modulo $p$. Write their diagonals as $(a_1,a_2)$ and $(b_1,b_2)$.
The new coordinates are $(a_1b_1z_1,a_2b_2z_2)$ modulo $p$.
The two forms agree, so substituting $(z_1,z_2)=(1,1)$ gives
$a_1b_1a_2b_2\equiv1$. Returning to our common reduced basis gives a
matrix $R_0$ conjugate over $\Z_p$ to $\operatorname{diag}(a_1b_1,a_2b_2)$
such that
\[
 V\equiv UR_0\pmod{p},\qquad \det R_0\equiv1\pmod{p}.
\]

The matrix $S$ is invertible over $\Z_p$ since $\det S=D/4$ and
$p\nmid2D$. Put $R=S^{-1}X$, $Z=V-UR$.
The columns of $UR$ are the orthogonal projections of the columns of
$V$ onto the plane of $U$. In fact
\[
 S(R-R_0)=U^tQ(V-UR_0)\equiv0\pmod{p}.
\]
Using $Z=(V-UR_0)-U(R-R_0)$ and $U^tQV=X=SR$ gives
\[
 U^tQZ=0,\quad Z\equiv0\pmod {p},\quad R\equiv R_0\pmod {p}.
\]
Expanding the Gram matrix of $V$ explains why the modulus doubles in
the exponent. We have
\[
 \begin{aligned}
 S&=(UR+Z)^t Q(UR+Z)\\
  &=R^tSR+R^t(U^tQZ)+(U^tQZ)^tR+Z^tQZ\\
  &=R^tSR+Z^tQZ\equiv R^tSR\pmod{p^2}.
 \end{aligned}
\]
Taking determinants and cancelling the unit $\det S$ gives
$(\det R-1)(\det R+1)\equiv0\bmod p^2$. Since $\det R\equiv1\bmod p$
and $p$ is odd, the second factor is a unit. Thus $\det R\equiv1\bmod p^2$.
Right multiplication by $R^{-1}$ in the preceding matrix congruence
gives $R^tS\equiv SR^{-1}$. Cayley--Hamilton gives
$R+(\det R)R^{-1}=(\tr R)1_2$. Using $X=SR$ now gives
\[
 X+X^t\equiv S(R+R^{-1})\equiv(\tr R)S,\quad
 \det X\equiv\Delta\pmod{p^2}.
\]
At each prime take $s_0=\tr R/2$ modulo $p^2$. The symmetric part of
$X$ is then $s_0S$ modulo $p^2$. Adding its skew part gives
\[
 X\equiv
 \begin{pmatrix}As_0&B_0s_0/2+v\\B_0s_0/2-v&Cs_0\end{pmatrix},
 \qquad \det X\equiv\Delta s_0^2+v^2\pmod{p^2},
\]
where $v=(x_2-x_3)/2$.
Combining the primes gives a single $s_0\bmod M$ satisfying
\[
 \begin{aligned}
 (x_1,x_2+x_3,x_4)&\equiv s_0(A,B_0,C),\\
 \Delta s_0^2+v^2&\equiv\Delta\pmod M .
 \end{aligned}\tag{13}\label{eq:13}
\]
All denominators here are units modulo $M$. In particular $A$ is invertible modulo
$M$ by construction, even when it has common factors with $D$.

Write $\mathcal X$ for the set of matrices $X$ realized by collisions with distinct
planes, over our finite set of coarse classes. We first count these matrices without
multiplicity using \eqref{eq:11}--\eqref{eq:13}. Only after that count will we use \eqref{eq:C} to restore the
weight in \eqref{eq:F}.

\section{Counting the cross terms}\label{sec:count}

\begin{proposition}\label{prop:unweighted}
For the parameters chosen in Section~\ref{sec:split}, uniformly over
the admissible primes and for fixed compact truncation,
\[
 \#\mathcal X\le D^{1/2-3\alpha+o(1)}.\tag{U}\label{eq:U}
\]
\end{proposition}

We begin by computing the polynomial in \eqref{eq:11}. Write $b=B_0/2$,
$J=\operatorname{adj}(S)=\left(\begin{smallmatrix}C&-b\\-b&A\end{smallmatrix}\right)$,
$z=x_2+x_3$ and $d_X=x_1x_4-x_2x_3$. The Schur complement gives
\[
 \begin{aligned}
 \DetF(X)&=\Delta^2\det(1-S^{-1}X^tS^{-1}X)\\
 &=\Delta^2-\tr(JX^tJX)+d_X^2\\
 &=(d_X-\Delta)^2-\bigl(\tr(JX^tJX)-2\Delta d_X\bigr).
 \end{aligned}
\]
To evaluate the last bracket multiply
\[
 JX=\begin{pmatrix}
 Cx_1-bx_3&Cx_2-bx_4\\
 Ax_3-bx_1&Ax_4-bx_2
 \end{pmatrix}.
\]
Interchanging $x_2$ and $x_3$ gives $JX^t$. Taking the trace of the
product yields
\[
 \begin{aligned}
 \tr(JX^tJX)={}&C^2x_1^2+A^2x_4^2+AC(x_2^2+x_3^2)\\
 &-2b(Cx_1+Ax_4)z+2b^2(x_1x_4+x_2x_3).
 \end{aligned}
\]
Since $\Delta=AC-b^2$, subtraction of $2\Delta d_X$ changes the
coefficient of $x_1x_4$ to $4b^2-2AC$ and that of $x_2x_3$ to $2AC$.
The bracket is therefore
\[
 (Cx_1-Ax_4)^2+4b^2x_1x_4-2b(Cx_1+Ax_4)z+ACz^2 .
\]
Factoring the final three terms gives the identity we will use twice,
\[
 \DetF=(x_1x_4-x_2x_3-\Delta)^2-(Cx_1-Ax_4)^2
       -(B_0 x_1-Az)(B_0 x_4-Cz).\tag{14}\label{eq:14}
\]
If we fix $x_1,x_2,x_3$, this is a quadratic in $x_4$ with leading
coefficient $x_1^2-A^2$. At $x_1=\pm A$ we shall instead fix
$x_1,z,x_4$ and vary $v=(x_2-x_3)/2$. The result of this second
calculation will also be needed in the weighted count.

\begin{lemma}[Fixing three cross terms]\label{lem:triple}
Fix half-integral $x_1,z,x_4$ with $z=x_2+x_3$ and the bounds
implied by \eqref{eq:12}. Put
\[
 \mathcal A=(Cx_1-Ax_4)^2+(B_0x_1-Az)(B_0x_4-Cz).
\]
Then $\mathcal A\ge0$, with equality exactly when
$(x_1,z,x_4)=s'(A,B_0,C)$ for some $s'\in\Q$. If $\mathcal A\ne0$,
there are at most $D^{o(1)}$ choices of $(x_2,x_3)$ satisfying
\eqref{eq:11}--\eqref{eq:12} with half-integral entries. This includes
the case $x_0=0$.
\end{lemma}
\begin{proof}
Put $u=Cx_1-Ax_4$ and $w=z-B_0x_1/A$. Then
\[
 B_0x_1-Az=-Aw,\qquad B_0x_4-Cz=-B_0u/A-Cw .
\]
Completing the square gives
\[
 \mathcal A=u^2+B_0uw+ACw^2=(u+B_0w/2)^2+\Delta w^2 .
\]
Since $\Delta>0$, equality holds if and only if $u=w=0$.
Solving these two equations gives $s'=x_1/A$.

In a quaternion basis the reduced norm is diagonal of the form
$\langle 1,a,b,ab\rangle$. Its determinant is $(ab)^2$. Scaling
the form by $c$ multiplies its determinant by $c^4$, and a change
of basis multiplies it by the square of the change-of-basis
determinant. Thus $\det Q=\kappa^2$ for some $\kappa\in\Q^\times$.
As $x_2x_3=z^2/4-v^2$, equations \eqref{eq:11} and \eqref{eq:14} give
\[
 R=x_1x_4-z^2/4+v^2-\Delta,\qquad
 (R-\kappa x_0)(R+\kappa x_0)=\mathcal A .
\]
Although the expression for $w$ contains $A$ in the denominator,
the formula for $\mathcal A$ in the statement has bounded
denominators. More explicitly, $4v$ is integral and $16R$ is
integral. Choose an integer $b_*>0$ divisible by $16$ and by the
denominator of $\kappa$. For $\mathcal A\ne0$ the integers
\[
 r_-=b_*(R-\kappa x_0),\qquad r_+=b_*(R+\kappa x_0)
\]
have fixed product $b_*^2\mathcal A\ne0$ of size $D^{O(1)}$ by
\eqref{eq:12}. There are at most $2\tau(|b_*^2\mathcal A|)=D^{o(1)}$
ordered factorizations, counting both signs. Each gives
\[
 R=\frac{r_-+r_+}{2b_*},\qquad
 v^2=R-x_1x_4+z^2/4+\Delta .
\]
There are at most two choices of $v$, and then $x_2=z/2+v$ and
$x_3=z/2-v$. The finitely many target lattices allow a common
choice of $b_*$. The argument also applies when $r_-=r_+$.
\end{proof}
\subsection{When the minimum is below the balanced range}
As in \cite[Section 6.1]{KWY}, we first use the short range for $x_1$.
Assume $D^{\delta_0}<A\le D^{1/2-5\gamma}$, so $\alpha=\gamma$.
First suppose $x_1=\varepsilon A$ with $\varepsilon=\pm1$. One
cannot infer $V_1=\varepsilon U_1$ from the vanishing of the norm of
their difference in signature $(2,2)$. For instance, for the determinant
form $1_2$ and $1_2+E_{12}$ have norm and mutual pairing one, while
their difference is a nonzero vector of norm zero. We fix the triple
$(x_1,z,x_4)$ with $z=x_2+x_3$. Since $A$ is a unit modulo $M$, \eqref{eq:13}
gives $s_0\equiv\varepsilon$, fixing $2z$ and $2x_4$ modulo $M$.
There are $O((1+\sqrt D/M)(1+C/M))$ triples by \eqref{eq:12}.

If $\mathcal A\ne0$, each such triple contributes at most
$D^{o(1)}$ matrices by Lemma~\ref{lem:triple}. If $\mathcal A=0$,
the same lemma forces $s'=\varepsilon$, leaving one triple per sign.
Now \eqref{eq:13} gives $v^2\equiv0\bmod M$. Since $M=m^2$ and $m$
is odd, $m\mid4v$. The bound $|4v|\ll\sqrt D$ leaves
$O(1+\sqrt D/m)$ choices.

For $x_1\ne\pm A$ we have
\[
 s_0\equiv x_1/A,\quad z\equiv B_0x_1/A,\quad
 v^2\equiv\frac{\Delta}{4A^2}\,4(A^2-x_1^2)\pmod M .
\]
The coefficient $\Delta/(4A^2)$ is a unit. The number of possible residues
of $v$ is at most
\[
 2^{\omega(M)}\sqrt{\gcd(M,4(A^2-x_1^2))}.
\]
For a congruence $v^2\equiv b\bmod p^e$
put $k=\min(e,v_p(b))$. If $k=e$ there are $p^{\lfloor e/2\rfloor}$
solutions. Otherwise $k$ must be even, and division by $p^k$ leaves at most
two unit square roots modulo $p^{e-k}$, each allowing $p^{k/2}$ lifts for
$v/p^{k/2}$. Multiplication gives the stated bound.

To sum this estimate set $u=2x_1$ and let
$g=\gcd(M,(2A-u)(2A+u))$. No odd prime dividing $M$ divides both
factors, since their sum is $4A$. Thus for each $p^e\Vert g$ we have
$u\equiv2A$ or $-2A\bmod p^e$. The signs can be chosen independently,
so there are at most $2^{\omega(g)}$ residue classes modulo $g$.
Each contains $O(A/g+1)$ integers with $|u|\le 2c_*A$. Consequently the
total number of pairs consisting of $x_1$ and a residue for $v$ is
\[
 \begin{aligned}
 &\ll 2^{\omega(M)}
   \sum_{\substack{g\mid M\\g\le4c_*^2A^2}}
         2^{\omega(g)}\sqrt g\,(A/g+1)\\
 &\le 4^{\omega(M)}\tau(M)
       \max_{1\le g\le4c_*^2A^2}(A/\sqrt g+\sqrt g)
 \ll A D^{o(1)}.
 \end{aligned}
\]
Here $g\le|4A^2-u^2|\le4c_*^2A^2$ since the difference is nonzero.
The equations $2x_2=z+2v$, $2x_3=z-2v$ determine one residue for
each doubled cross term. By \eqref{eq:12} they admit together
$O((1+\sqrt D/M)^2)=O(D/M^2)$ lifts. Thus there are
$\ll D^{o(1)}AD/M^2$ triples.

To count the remaining variables put $T=2x_4$ and fix the triple
$(x_1,x_2,x_3)$. Choose a positive integer $l$ depending only on the
target lattice that clears the denominators of $\det Q$ and of the polynomial
$\DetF$ in $T$. Such a choice is uniform because all Gram entries are
half-integral. To make the coefficients explicit put
$h_0=x_2x_3+\Delta$ and $h_1=B_0x_1-Az$. Then \eqref{eq:14} reads
\[
 \DetF=(x_1T/2-h_0)^2-(Cx_1-AT/2)^2-h_1(B_0T/2-Cz).
\]
Collecting in descending powers gives $l\DetF=-aT^2+b_1T+c_0'$ with
\[
 \begin{aligned}
 a&=l(A^2-x_1^2)/4\ne0,\\
 b_1&=l(-x_1h_0+ACx_1-B_0h_1/2),\\
 c_0'&=l(h_0^2-C^2x_1^2+Czh_1),\qquad q_0=l\det Q>0 .
 \end{aligned}
\]
By \eqref{eq:11}, $-aT^2+b_1T+c_0'=q_0 x_0^2$. Multiplying by $4a$ and
completing the square yields
\[
 (2aT-b_1)^2+4a q_0 x_0^2=b_1^2+4ac_0'.
\]
In this paragraph only, write the resulting equation as
$u^2+c x_0^2=n$ with $u=2aT-b_1$, $c=4a q_0\ne0$ and
$n=b_1^2+4ac_0'$. The map $T\mapsto u$ is injective and
$|c|,|n|,|u|,|x_0|\ll D^{O(1)}$ by \eqref{eq:12}. If $c>0$, negative $n$
is impossible and $n=0$ gives just one pair. If $c<0$ we must exclude
$n=0$, since otherwise a split equation could contribute a whole line.
Writing $b=B_0/2$ again, the discriminant in $T$ factors as
\[
 n=\frac{l^2}{A^2}\prod_{y=x_2,x_3}
   \left((Ay-bx_1)^2+\Delta(x_1^2-A^2)\right),
\]
where the two factors are counted with multiplicity. We verify the
factorization by diagonalizing $S$ without changing the determinant.
In each pair of columns subtract $b/A$ times the first column from
the second. This change has determinant one and replaces $S,X$ by
\[
 S'=\operatorname{diag}(A,\Delta/A),\qquad
 X'=\begin{pmatrix}x_1&\xi\\ \zeta&T'\end{pmatrix},
\]
where
\[
 \xi=x_2-\frac bA x_1,\quad \zeta=x_3-\frac bA x_1,\quad
 T'=\frac T2-\frac bA(x_2+x_3)+\frac{b^2}{A^2}x_1.
\]
Put $e=x_1^2-A^2$. Applying \eqref{eq:14} with zero middle coefficient
and last diagonal entry $\Delta/A$ yields
\[
 \begin{aligned}
 \DetF
 &=(x_1T'-\xi\zeta-\Delta)^2
       -(\Delta x_1/A-AT')^2-\Delta(\xi+\zeta)^2\\
 &=e(T')^2-2x_1\xi\zeta\,T'
       +\xi^2\zeta^2-\Delta(\xi^2+\zeta^2)-\Delta^2 e/A^2 .
 \end{aligned}
\]
Here the linear terms in $\Delta x_1 T'$ and the constant terms in
$\Delta\xi\zeta$ have cancelled. For a quadratic polynomial the
substitution $T'=T/2+\text{constant}$ multiplies the discriminant
by $1/4$. Multiplication of the polynomial by $l$ multiplies it
by $l^2$. Thus
\[
 \begin{aligned}
 n/l^2
 &=x_1^2\xi^2\zeta^2
 -e\big(\xi^2\zeta^2-\Delta(\xi^2+\zeta^2)-\Delta^2 e/A^2\big)\\
 &=A^2\xi^2\zeta^2+\Delta e(\xi^2+\zeta^2)+\Delta^2e^2/A^2\\
 &=A^{-2}(A^2\xi^2+\Delta e)(A^2\zeta^2+\Delta e).
 \end{aligned}
\]
This is the claimed expression. For $c<0$ we have $x_1^2>A^2$,
so both factors are positive, hence $n>0$.

For $n\ne0$, if $-c$ is a square, factor the equation over $\Z$ and
use the divisor bound. Otherwise $u+x_0\sqrt{-c}$ generates an ideal of
norm $|n|$ in the maximal order of $\Q(\sqrt{-c})$. For each prime
power $p^e\Vert n$ there are at most $e+1$ allocations of ideal
exponents, hence at most $\tau(|n|)$ ideals. An imaginary quadratic
field has at most six units. In a real quadratic field both embeddings
of our generator have size at most $D^{O(1)}$ and at least $D^{-O(1)}$
since the norm is a nonzero integer. Generators of one ideal differ
by units. Any real quadratic unit of absolute value $u_0>1$ in one
embedding has $u_0\ge(1+\sqrt5)/2$, by considering its integral trace
$u_0\pm u_0^{-1}$ after changing sign. Thus only $O(\log D)$
generators per ideal are in this range, uniformly in the field.

Each nonexceptional triple therefore gives $D^{o(1)}$ possibilities.
Including the two exceptional values of $x_1$, we obtain
\[
 \#\mathcal X\ll D^{o(1)}
 \left(\frac{AD}{M^2}+
       (1+\sqrt D/M)(1+C/M)+1+\sqrt D/m\right).
\]
Here $AD/M^2\le D^{1/2-5\gamma+2\gamma+o(1)}$,
$C/M\ll D^{1/2+\gamma-\delta_0+o(1)}$ and
$\sqrt D/m=D^{1/4+\gamma/2+o(1)}$. As $\delta_0\ge40\gamma$, the
whole expression is at most $D^{1/2-3\alpha+o(1)}$ in this range.

\subsection{The tangent lattice}
Suppose now that $A>D^{1/2-5\gamma}$ and $\alpha=6\gamma$. We adapt the tangent
lattice argument of \cite[Lemmas 6.4--6.6]{KWY} to $m=\prod_i p_i$. Reduce \eqref{eq:13}
first modulo $m$. There are $\ll mD^{o(1)}$ possibilities for
\[
 w=(s_0,v)\pmod m,\qquad \Delta s_0^2+v^2=\Delta\pmod m
\]
by the following count. Modulo $p$ there are at most two $v$ for every
$s_0$. Since $m$ is square-free, multiplication gives at most
$\prod_{p\mid m}2p=2^{\omega(m)}m$
choices for $w$. Formula \eqref{eq:13} then determines $2X$ modulo $m$.

Choose one solution $X_w$ for each $w$ that occurs. Put $y=2(X-X_w)/m\in\Z^4$ in
entry order. Subtracting \eqref{eq:13} modulo $m^2$ and dividing by $m$ gives the linear
conditions
\[
 \begin{aligned}
 (y_1,y_2+y_3,y_4)&\equiv z(A,B_0,C),\\
 u&=(y_2-y_3)/2,\qquad \Delta s_0 z+v u\equiv0\pmod m .
 \end{aligned}\tag{15}\label{eq:15}
\]
For the last equation take lifts $(s_*,v_*)$ belonging to $X_w$.
The lifts belonging to $X$ differ by $(mz/2,mu/2)$ modulo $m^2$, since
$v=(x_2-x_3)/2$. Thus
\[
 \Delta(s_*+mz/2)^2+(v_*+mu/2)^2-(\Delta s_*^2+v_*^2)
 \equiv m(\Delta s_*z+v_*u)\pmod{m^2}.
\]
In particular the tangent equation in \eqref{eq:15} only uses $w$. Here $z$ is
a local parameter for the difference of lifts, distinct from the sum
$x_2+x_3$ in \eqref{eq:14}.

For each $p^e\Vert m$ at least one of $\Delta s_0,v$ is a unit modulo $p$,
since the conic has unit right hand side. The linear equation therefore
admits exactly $p^e$ pairs $(z,u)$ modulo $p^e$. Such a pair determines
$y$ by $y_1=Az$, $y_4=Cz$, $y_2=B_0z/2+u$, $y_3=B_0z/2-u$ modulo $p^e$.
It can be recovered from $y$ since $A$ and $2$ are units. The Chinese
remainder theorem gives exactly $m$ vectors among $m^4$ residue vectors. The lattice
$\Lambda_w$ defined by \eqref{eq:15} has index $m^3$ and contains $m\Z^4$.

The coordinate bounds in \eqref{eq:12} apply to both $X$ and $X_w$, so
$|y_i|\ll H_i$ with $H=(A,\sqrt D,\sqrt D,C)/m$. Put
$T_H=\operatorname{diag}(H_1^{-1},\ldots,H_4^{-1})$. Let
$\lambda_k$ be the smallest radius of a Euclidean ball containing $k$
independent vectors of $T_H\Lambda_w$, and set $B_k=1/\lambda_k$.
Thus $B_1\ge B_2\ge B_3\ge B_4$.

Here we need an integral basis, since we shall count by its coefficients.
We recall the construction in fixed dimension. Take a shortest nonzero
vector of length $\lambda_1$ and project the lattice orthogonally to its
complement. The vector is primitive and can be completed to a basis,
so the projection is again a lattice with kernel generated by that vector.
The $k$-th minimum of the projection is at most $\lambda_{k+1}$, as
$k+1$ independent vectors project to at least $k$ independent vectors.
Inductively lift a basis from the projection, subtracting integer multiples
of the first vector so that the component along it has length at most
$\lambda_1/2$. These lifts and the first vector generate the original
lattice, and their lengths are $\ll\lambda_k$ in the corresponding order.
Call this basis $\widetilde b_k$ and set $b_k=T_H^{-1}\widetilde b_k$.
For the vectors $y$ under consideration we obtain
\[
 |b_{ki}|\ll H_i/B_k,\quad y=\sum n_k b_k,\quad |n_k|\ll B_k .
\]
For the coordinate bound on $n_k$, let $\widetilde b_k,\widetilde y$
denote the scaled vectors. Replacing the $k$-th basis column by
$\widetilde y$, which has bounded length, bounds the determinant in the
numerator of Cramer's rule by $O(\prod_{i\ne k}\lambda_i)$. The original
determinant is comparable to $\prod_i\lambda_i$ by Minkowski's second
theorem. Their quotient is $O(1/\lambda_k)$.

In these coordinates the scaled lattice has covolume
\[
 \frac{[\Z^4:\Lambda_w]}{H_1H_2H_3H_4}
 =\frac{m^3}{ACD/m^4}\asymp\frac{m^7}{D^2}.
\]
The four vectors $m e_i$ have scaled lengths $m/H_i\le m^2/A$,
so $\lambda_4\le M/A$. Taking reciprocals gives
\[
 B_4\gg A/M\ge D^{\gamma+o(1)},\qquad
 \prod B_k\asymp D^2/m^7=D^{1/4+(7/2)\alpha+o(1)} .\tag{16}\label{eq:16}
\]
Here $A/M\ge D^{\alpha-5\gamma}=D^\gamma$ by the choice
$\alpha=6\gamma$. In particular all the $B_k$ grow, and replacing a count
of $O(1+B_k)$ integers by $O(B_k)$ is uniform in $w$.

We can now see which saving is necessary. Counting the entire box
for every $w$ gives at most
\[
 D^{o(1)}m\prod_{k=1}^4 B_k
 \ll D^{o(1)}D^2m^{-6}=D^{1/2+3\alpha+o(1)},
\]
where the product is bounded uniformly in $w$ by \eqref{eq:16}. To obtain \eqref{eq:U}
we need a factor $D^{-6\alpha}$. A bound of order $H^{3/5}$ in place
of $H$ on a line of length $H=B_2$ gives the factor $B_2^{-2/5}$.
This suffices when $B_2\ge D^{16\alpha}$ because $32/5>6$.
We first handle the remaining boxes by counting their directions.

\subsection{When the second interval is short}
Suppose $B_2\le D^{16\alpha}$. Since $B_3,B_4\le B_2$, \eqref{eq:16} gives
\[
 B_1=\frac{\prod_{k=1}^4 B_k}{B_2B_3B_4}
 \gg D^{1/4+(7/2)\alpha-48\alpha+o(1)}.
\]
We have $C\ll D/A\ll D^{1/2+5\gamma}$ and
$m=D^{1/4-\alpha/2+o(1)}$. Subtracting the exponents for $m$ and $B_1$
from that for $C$ gives
\[
 (1/2+5\gamma)-(1/4-\alpha/2)
    -(1/4+(7/2)\alpha-48\alpha)=45\alpha+5\gamma .
\]
Since $\alpha=6\gamma$, the nonzero vector $t=b_1$ therefore satisfies
\[
 \|t\|_\infty\ll\frac{C}{mB_1}
 \le D^{45\alpha+5\gamma+o(1)}\le D^{46\alpha+o(1)}<m
\]
in the original coordinates. We count the possible $w$ admitting a fixed $t$. The
first part of \eqref{eq:15} fixes $z=t_1/A$ and $u=(t_2-t_3)/2$ modulo $m$, and gives
\[
 g_0=\gcd(m,t_1,t_2,t_3,t_4)=\gcd(m,z,u).
\]
For the gcd identity, the formulas for $y$ after \eqref{eq:15} express the
four coordinates as linear combinations of $z,u$ modulo $m$ and give
the reverse expressions because $2A$ is invertible. At $p\mid m$
with $p\nmid g_0$ the equation $\Delta z s_0+uv=0$ over $\mathbb F_p$
cuts out a line parametrized by $(s_0,v)=r(u,-\Delta z)$. The conic
gives $(\Delta u^2+\Delta^2 z^2)r^2=\Delta$, with at most two
solutions. For $p\mid g_0$ the full conic has at most $2p$ points.

Multiplying over $p$ gives the bound $2^{\omega(m)}g_0$ for the number
of possible $w$ attached to a single $t$. To sum over $t$ use the four
original integer coordinates. For $T=D^{46\alpha+o(1)}$ we have
\[
 \begin{aligned}
 \#\{t:0<\|t\|_\infty\le T\}&\le(2\lfloor T\rfloor+1)^4
      \ll D^{184\alpha+o(1)},\\
 \#\{w:B_2\le D^{16\alpha}\}&\ll
      2^{\omega(m)}T(2\lfloor T\rfloor+1)^4
      \ll D^{230\alpha+o(1)} .
 \end{aligned}
\]
Indeed $g_0$ divides each nonzero coordinate, so $g_0\le T$. A residue
$w$ may be counted several times, which is harmless for this upper bound.
Using \eqref{eq:16} for each $w$ now gives
\[
 \#\{X:B_2\le D^{16\alpha}\}\ll D^{1/4+(230+7/2)\alpha+o(1)}\le D^{1/2-3\alpha+o(1)}
\]
since $(230+7/2+3)\alpha\le236.5\cdot6\cdot10^{-5}<1/4$.

\subsection{The two exceptional planes}\label{sec:planes}
If $B_2>D^{16\alpha}$, fixing $w,n_3,n_4$ leaves a plane with two long intervals. A
square condition cannot give a saving if the polynomial is already a square on the
whole plane. We give a proof of the classification in \cite[Lemma 6.2(2)]{KWY} in
coordinates adapted to the metric $S$.

Write $Z=S^{-1/2}XS^{-1/2}$ and decompose
\[
 Z=\begin{pmatrix}u+x&v'+y\\-v'+y&u-x\end{pmatrix},
 \quad U_0=u^2+(v')^2,\quad V_0=x^2+y^2
\]
over the reals. The two columns in these coordinates have total squared length
$2(U_0+V_0)$ and $\det Z=U_0-V_0$. The Schur complement and
$\det(1-Z^t Z)=1-\tr(Z^t Z)+(\det Z)^2$ give
\[
 \DetF(X)/\Delta^2=\det(1-Z^t Z)=(U_0-V_0-1)^2-4V_0 .
\]
\begin{lemma}
If $\DetF$ is a square in the real polynomial ring of an affine plane, the plane is
one of the two planes given by
\[
 \begin{aligned}
 U_0=0&\iff x_2=x_3,\quad Cx_1+Ax_4=B_0x_2,\\
 V_0=0&\iff Cx_1=Ax_4,\quad B_0x_4=C(x_2+x_3).
 \end{aligned}
\]
\end{lemma}
\begin{proof}
On such a plane write the right side of the determinant identity as $R^2$. Then
\[
 4V_0=(U_0-V_0-1-R)(U_0-V_0-1+R).
\]
If either factor vanishes identically, then $V_0=0$. Suppose both
are nonconstant. Their degrees add to at most two, so both are affine
linear. Adding shows that $U_0$ and $V_0$ have the same quadratic part.
For a vector $(\dot u,\dot v',\dot x,\dot y)$ in the direction space this
says $\dot u^2+(\dot v')^2=\dot x^2+\dot y^2$. A vector in the kernel
of projection to $(x,y)$ must vanish. The projection between two real
planes is therefore an affine isomorphism. In these coordinates $V_0$
is $x^2+y^2$, whose zero set consists of a single real point. A product
of two nonconstant real affine functions vanishes on a line, a contradiction.

If one factor is a nonzero constant $c$, the other equals $4V_0/c$.
Adding gives
\[
 2(U_0-V_0-1)=c+4V_0/c,\qquad
 U_0=1+c/2+(1+2/c)V_0 .
\]
Write $\sigma=1+2/c$. In each direction the corresponding squared
lengths satisfy $\dot u^2+(\dot v')^2=\sigma(\dot x^2+\dot y^2)$.
A negative $\sigma$ would force every direction to vanish. For $\sigma>0$
the two projections are injective and hence onto. Both squared norms
then attain minimum zero. Minimizing the affine relation gives $1+c/2=0$,
which would imply $\sigma=0$. The only remaining possibility is $\sigma=0$,
when $c=-2$ and $U_0=0$.
To recover the equations in $X$, note that $U_0=0$ means $Z$ is symmetric
and traceless. Equivalently $X$ is symmetric and
\[
 0=\Delta\tr(S^{-1}X)=Cx_1+Ax_4-B_0(x_2+x_3)/2.
\]
On the other hand $V_0=0$ means $(Z+Z^t)/2=u1_2$, or
$(X+X^t)/2=uS$. Eliminating $u$ gives the second pair of equations.
\end{proof}

On the first plane $v=0$. Substituting \eqref{eq:13} into the trace equation gives
$2\Delta s_0\equiv0\bmod M$. As $2\Delta$ is a unit, this gives
$s_0\equiv0$, contrary to $\Delta s_0^2+v^2\equiv\Delta\bmod M$. On
the second, $(x_1,x_2+x_3,x_4)=s'(A,B_0,C)$. Choose integers $a,b,c$
with $aA+bB_0+cC=1$. Then
$2s'=a(2x_1)+b(2x_2+2x_3)+c(2x_4)$ is integral and $|s'|\le c_*$
by \eqref{eq:12}. For each of these boundedly many values we have
$s_0\equiv s'\bmod M$, so $v^2\equiv\Delta(1-(s')^2)\bmod M$.
If $s'\ne\pm1$ the right side is a unit for all sufficiently large $D$ because
the auxiliary primes tend to infinity and avoid $2D$. Thus there are
at most $2^{\omega(M)}$ residues for $4v$, giving
$D^{o(1)}(1+\sqrt D/M)$ choices by \eqref{eq:12}. If $s'=\pm1$ then $m\mid4v$,
giving $O(1+\sqrt D/m)$ choices. In either case the sum $x_2+x_3$
and difference $2v$ determine both entries. The whole exceptional set
therefore contributes $\ll D^{1/4+\alpha/2+o(1)}$.
There is no further factor for the number of planes in the slicing.
Each matrix fixes $w$ and then the four integer coefficients in its
chosen basis.

\subsection{The square condition on a line}
The determinant method in \cite[Section 6.4 and Theorem A.1]{KWY} estimates the
number of points on the curves cut out on individual lines. The lower bound on $B_2$
permits the following larger sieve argument here.

\begin{lemma}\label{lem:sieve}
Suppose $D^{16\alpha}\le H\le D^{O(1)}$ and $P\in\Z[T]$ has degree at most four and
height $D^{O(1)}$. If $P$ is not a square in $\C[T]$, then in any interval of length
$O(H)$ there are $O_\alpha(H^{3/5})$ integers $n$ for which $P(n)$ is an integer
square.
\end{lemma}
\begin{proof}
Factor $P=c\prod P_i^{e_i}$ over $\Z$ into distinct primitive
irreducibles with multiplicities. Some $e_i$ is odd since every complex
constant is a square. To check the height bound, the leading coefficients
divide that of $P$, and every root has absolute value at most one plus
the height of $P$ by the elementary root bound. Expanding each factor
from its roots gives height $D^{O(1)}$. Let $N_0$ be the absolute value
of the product of $2c$, the leading coefficients, the discriminants
and the pairwise resultants of the factors. All are nonzero, and these
determinants have bounded size and entries of polynomial height.
Thus $1\le N_0\le D^{O(1)}$.

For $p\nmid N_0$, let $\chi_p$ be the quadratic character extended by
zero and put $P_*=c\prod_{e_i\ {\rm odd}}P_i$. Its reduction is
nonconstant and squarefree. Let $\nu(p)$ count the residues at which
$P$ is a square, including zero. The exact indicator of a square at $a$ is
$(1+\chi_p(a)+\mathbf{1}_{a=0})/2$. Thus
\[
 \begin{aligned}
 2\nu(p)&=p+\sum_{x\bmod p}\chi_p(P(x))+\#\{x\bmod p:P(x)=0\}\\
 &=p+\sum_{x\bmod p}\chi_p(P_*(x))+O(1)
 \le p+(\deg P_*-1)\sqrt p+O(1).
 \end{aligned}
\]
Only zeros of the removed factors can affect the second line, at most
four residues. The last inequality is the Weil bound for a quadratic
character of a squarefree polynomial. If $\nu(p)=0$ the assertion follows.
Otherwise $\nu(p)\le p/2+C\sqrt p$, so
\[
 \frac1{\nu(p)}\ge\frac{2}{p}(1+2C/\sqrt p)^{-1}
 \ge\frac2p-\frac{4C}{p^{3/2}} .
\]
The error summed with weight $\log p$ is bounded. The cost of excluding
the primes dividing $N_0$ satisfies
\[
 \sum_{p\mid N_0}\frac{\log p}{p}
 \le\sum_{p\le\log D}\frac{\log p}{p}+\frac{\log N_0}{\log D}
 \ll\log\log(3D).
\]
Take $Z_0=H^{3/5}$ and let $\mathcal P$ be the good primes up to $Z_0$.
Mertens' estimate $\sum_{p\le Z}(\log p)/p=\log Z+O(1)$ yields
\[
 \sum_{p\in\mathcal P}\frac{\log p}{\nu(p)}
 \ge \tfrac65\log H-O(\log\log(3D))\ge\tfrac{11}{10}\log H .
\]
In the last step we used $\log H\ge16\alpha\log D$.

Suppose the interval contains $J\ge1$ solutions. For a good prime let
$J_a$ count the solutions in residue class $a$. Cauchy--Schwarz gives
\[
 \sum_a J_a(J_a-1)=\sum_a J_a^2-J\ge J^2/\nu(p)-J.
\]
On the other hand, a fixed ordered pair of distinct solutions $n,n'$
contributes at most $\sum_{p\mid n-n'}\log p\le\log(CH)$, since the
interval has length at most $CH$. Summing in the two orders gives
\[
 \sum_{p\in\mathcal P}(J^2/\nu(p)-J)\log p
 \le J(J-1)\log(CH).
\]
Divide by $J$ and collect the terms containing $J$ on the left. Then
\[
 J\bigl(\tfrac{11}{10}\log H-\log(CH)\bigr)
 \le \sum_{p\le Z_0}\log p\ll Z_0.
\]
For large $D$ the parentheses are at least $(\log H)/20$, giving
$J\ll H^{3/5}/\log H$. Only interval length entered the argument.
\end{proof}

\begin{proof}[Completion of the proof of Proposition~\ref{prop:unweighted}]
For fixed $w,n_3,n_4$ as in Section~\ref{sec:planes}, set
\[
 P(n_1,n_2)=c^2\,\DetF(X)/\det Q
\]
where $c$ is a fixed positive integer clearing denominators. This is possible since
$X=X_w+(m/2)\sum_k n_k b_k$ and the target lattices range over a fixed finite set.
Its degree is at most four and \eqref{eq:12}, \eqref{eq:16} and the basis bounds give height
$D^{O(1)}$. By \eqref{eq:11} it takes integer square values at the solutions. We have disposed
of the planes on which it is a real square.

We explain the specialization step of \cite[Lemmas 6.3 and 6.7]{KWY}
in degree at most four. Put $q=\deg P$ and write $P_q$ for its top
homogeneous part. The polynomial $P_q(1,Z)$ is nonzero of degree at
most four. Among $j=1,\ldots,5$ choose one where it does not vanish.
On the line $n_1=T$, $n_2=jT+b$ write
\[
 P(T,jT+b)=a_0T^q+a_1(b)T^{q-1}+\cdots+a_q(b).
\]
Then $a_0=P_q(1,j)$ is a nonzero constant and $\deg a_k\le k$. The
allowed intercepts satisfy $|b|\ll B_2+5B_1\ll B_1$ and $|jT+b|\ll B_2$
gives a $T$-interval of length $O(B_2)$. The coefficients have height
$D^{O(1)}$, since \eqref{eq:16} and $B_4\gg1$ imply $|b|\ll D^{O(1)}$.

If $P=R^2$ over $\C$, then $\overline R^2=R^2$, hence
$\overline R=\pm R$. The positive sign is already treated. The negative
sign makes $P$ the negative of a real square. Its only possible nonnegative
values are zeros, at most four per line because $a_0\ne0$.

Suppose $P$ is not a complex square. Odd degree stays odd on each line.
In degree four choose $\lambda^2=a_0$ and compare with
\[
 (\lambda T^2+\beta T+\xi)^2
 =a_0T^4+2\lambda\beta T^3+(\beta^2+2\lambda\xi)T^2
       +2\beta\xi T+\xi^2 .
\]
The leading sign can be fixed by negating a putative root. Successive
coefficients force
\[
 \beta=\frac{a_1(b)}{2\lambda},\qquad
 \xi=\frac{a_2(b)-\beta^2}{2\lambda},\qquad
 a_3(b)-2\beta\xi=a_4(b)-\xi^2=0 .
\]
The first two quantities are polynomials of degrees at most one and two.
If both last expressions vanished identically, substituting
$T=n_1$, $b=n_2-jn_1$ would exhibit $P$ as a complex square. At least
one is a nonzero polynomial of degree at most four, so at most four
intercepts are exceptional. In degree two the same comparison leaves
only $4a_0a_2(b)-a_1(b)^2=0$, a nontrivial equation of degree at most
two. A constant polynomial is always a complex square.

Lemma~\ref{lem:sieve} now gives $O(B_2^{3/5})$ per ordinary line.
The exceptional lines cost $O(B_2)$ in total. Thus on each plane the
count is
\[
 \ll B_1B_2^{3/5}+B_2\ll B_1B_2\,B_2^{-2/5}.
\]
There are $O(B_3B_4)$ choices of the other two coefficients for each
$w$. Since $B_2>D^{16\alpha}$ the saving is at least
$D^{32\alpha/5}$. Using $m=D^{1/4-\alpha/2+o(1)}$ gives the exponent
\[
 2-6(1/4-\alpha/2)-32\alpha/5=1/2-17\alpha/5 .
\]
For the count $N_{\rm rem}$ on these remaining planes, summation over $w$ gives
\[
 N_{\rm rem}\ll D^{o(1)}m\,\frac{D^2}{m^7}D^{-32\alpha/5}
       =D^{1/2-(17/5)\alpha+o(1)} .
\]
Together with the preceding ranges this proves \eqref{eq:U}.
\end{proof}

\section{The packet measure and the proof of mixing}\label{sec:end}
By \eqref{eq:U} there are fewer cross matrices than there are indices in the packet. This does
not yet bound the number of collisions, since many pairs can have the same matrix. We
now use \eqref{eq:C} to compensate for the loss in \eqref{eq:F}.

\begin{proposition}\label{prop:coll}
For every list of $r$ distinct primes from $\mathcal P_0$, and
for the labels of Section~\ref{sec:gram} in the large shift range,
\[
 \sum_c\rho(c)^2\ll_{\Omega,B}D^{-1/2+o(1)}.
\]
More precisely, for every $\epsilon>0$ there is a constant depending
only on $\epsilon,\Omega,B$ such that for all sufficiently large $D$
\[
 \sum_c\rho(c)^2\le C_{\epsilon,\Omega,B}D^{-1/2+\epsilon}.
\]
\end{proposition}

\subsection{Local signs and the size of the weight}
Write $\mathcal X_d$ for the matrices in $\mathcal X$ of weight $d$. Recall
$n=d^2/\gcd(d^2,4)$. Since $n\mid D$, it is coprime to $M$. As in the proof of
\cite[Proposition 5.5, Case 1.2]{KWY}, one can fix the local signs at a cost of
$D^{o(1)}$. To bound $d$ itself we will need a divisibility that holds for every sign
pattern.

\begin{lemma}\label{lem:weight}
Every $X\in\mathcal X_d$ satisfies
\[
 d^2M\ll AC,\qquad d\ll(D/M)^{1/2}. \tag{17}\label{eq:17}
\]
\end{lemma}
\begin{proof}
If $x_2\ne x_3$, subtracting the off-diagonal entries in \eqref{eq:C}
gives $n\mid2(x_2-x_3)$. Use \eqref{eq:12} and the upper bound for $M$
separately to obtain
\[
 n\le |2(x_2-x_3)|\le4c_*\sqrt{AC},\qquad M\le\sqrt D .
\]
It follows that $nM\le4c_*\sqrt{AC}\sqrt D\ll AC$. This argument
uses divisibility by $n$ alone.

If $x_2=x_3$, \eqref{eq:13} gives $s_0^2\equiv1\bmod M$. At every prime power exactly dividing
$nM$ we therefore have $2X\equiv\pm2S$, by \eqref{eq:13} and \eqref{eq:C}. Consider the two integers
\[
 P_-=2(A-x_1)\cdot2(C+x_4),\qquad
 P_+=2(A+x_1)\cdot2(C-x_4).
\]
For a positive sign, the first factor of $P_-$ and the second factor of $P_+$ vanish
modulo that prime power. For a negative sign, the remaining factors vanish. Thus $nM$
divides both products. If one is nonzero this gives $nM\ll AC$ by \eqref{eq:12}.
If both are zero, then $(x_1,x_4)=\varepsilon(A,C)$ for a common sign.
Use the further integer $2A(2x_2)-2B_0x_1$, also divisible by $nM$ by
the same sign congruences, and of size $O(AC)$. To verify divisibility, modulo each prime power of $nM$ we have
$2x_2\equiv\pm B_0$ and $2x_1\equiv\pm2A$ with the same sign.
Thus $2A(2x_2)-B_0(2x_1)\equiv0$. If this integer too is zero then
$x_2=x_3=\varepsilon B_0/2$, so $X=\varepsilon S$. In this case
\[
 \begin{aligned}
 U^tQ(V-\varepsilon U)&=X-\varepsilon S=0,\\
 (V-\varepsilon U)^tQ(V-\varepsilon U)
 &=2S-\varepsilon(X+X^t)=0.
 \end{aligned}
\]
Both columns are now in the orthogonal complement of the full
positive two-plane, where the form is definite. They must both
vanish, contradicting distinctness of the planes. In all cases use $d^2\le4n$ to finish.

\end{proof}

\subsection{Summing the multiplicities}
Set $T_0=D^{3\alpha/2}$. For $d\le T_0$, Proposition~\ref{prop:unweighted} gives
\[
 \sum_{d\le T_0} d\,\#\mathcal X_d
 \le T_0\,\#\mathcal X\le D^{1/2-3\alpha/2+o(1)}.
\]
For $d>T_0$ we have $n>4$ once $D$ is large. Fix
$(x_1,z,x_4)$, where $z=x_2+x_3$, and use $\mathcal A$ as in
Lemma~\ref{lem:triple}.

\smallskip\noindent\emph{The proportional triples.}
If $\mathcal A=0$, that lemma gives $(x_1,z,x_4)=s'(A,B_0,C)$.
Applying B\'ezout coefficients for
$A,B_0,C$ to $(2x_1,2z,2x_4)$ gives $2s'\in\Z$ and $2s'\equiv\pm2$ at each prime
power in \eqref{eq:C}. Hence $n\mid(2s')^2-4$. As $|s'|\le c_*$ and
$n>D^{3\alpha}/4$, we obtain $s'=\pm1$ for sufficiently large $D$.
Now $m\mid 4v$ by \eqref{eq:13} and $n\mid4v$ by \eqref{eq:C}, where $v=(x_2-x_3)/2$.
If $v=0$, we have $X=\pm S$, excluded in Lemma~\ref{lem:weight}.
For nonzero $4v$ the number of choices is $O(\sqrt D/(mn))$,
without an additive constant. Thus at weight $d$ this case costs
\[
 \ll d\sqrt D/(mn)\ll \sqrt D/(md)\le D^{1/4+\alpha/2+o(1)} .
\]
\smallskip\noindent\emph{The other triples.}
Write $\mathcal X_d^*$ for the subset with $\mathcal A\ne0$.
Lemma~\ref{lem:triple} bounds the number of matrices over each
triple by $D^{o(1)}$, including in rank three. It remains to count
the triples satisfying both congruences.

There are $2^{\omega(n)}=D^{o(1)}$ choices of the signs in \eqref{eq:C}. They fix $2x_1$
modulo $n$. Once $x_1$ is chosen, \eqref{eq:13} determines $s_0\bmod M$ because $A$ is a unit
there. Both $2z$ and $2x_4$ now lie in single residue classes modulo $nM$. Put
$Y_1=A$, $Y_2=\sqrt D/M$, $Y_3=C/M$. Since $\delta_0\ge40\gamma>\alpha$,
$A>D^{\delta_0}$ and $AC\asymp D$, we have $Y_3\ll D^{1/2+\alpha-\delta_0+o(1)}$ and
$Y_1Y_3\ll D^{1/2+\alpha+o(1)}$. Hence
\[
 \begin{aligned}
 d\,\#\mathcal X_d^*&\ll D^{o(1)}d\prod_{k=1}^3(1+Y_k/d^2)\\
 &\ll D^{o(1)}\left(d+\frac{D^{1/2}}d+
 \frac{D^{1/2+\alpha}}{d^3}+\frac{D^{1/2+2\alpha}}{d^5}\right).
 \end{aligned}
\]
To make the four terms explicit, the expansion before estimation is
\[
 d+\frac{Y_1+Y_2+Y_3}{d}
   +\frac{Y_1Y_2+Y_1Y_3+Y_2Y_3}{d^3}
   +\frac{Y_1Y_2Y_3}{d^5}.
\]
We have $Y_1,Y_3\ll D^{1/2+o(1)}$ and $Y_2=D^{\alpha+o(1)}$.
The extra information $Y_1Y_3=AC/M\asymp D/M$ is needed for the middle
coefficient and the last one. Bounding $Y_1$ and $Y_3$ separately in
their product would lose a power of $D$.

For the term with no denominator use \eqref{eq:17}, so that
$d\ll(D/M)^{1/2}=D^{1/4+\alpha/2+o(1)}$. For the other three terms
substitute $d>D^{3\alpha/2}$. Suppressing a common factor of $D^{o(1)}$ gives
\[
 \begin{aligned}
 D^{1/2}/d&\le D^{1/2-3\alpha/2},\\
 D^{1/2+\alpha}/d^3&\le D^{1/2+\alpha-9\alpha/2}=D^{1/2-7\alpha/2},\\
 D^{1/2+2\alpha}/d^5&\le D^{1/2+2\alpha-15\alpha/2}=D^{1/2-11\alpha/2}.
 \end{aligned}
\]
Also $(1/2-3\alpha/2)-(1/4+\alpha/2)=1/4-2\alpha>0$. Thus the
largest contribution has the same exponent as the small weights. There
are $D^{o(1)}$ possibilities for $d$ since $d^2\mid D$. Including the small weights and the case $\mathcal A=0$
and applying \eqref{eq:F} over the finitely many coarse classes gives
\[
 \#\{\text{collisions on distinct planes}\}
  \ll D^{1/2-3\alpha/2+o(1)}. \tag{18}\label{eq:18}
\]
The fiber in \eqref{eq:F} already counts all realizations for fixed $i,j,X$, so the number of
fine cells does not enter as a further factor.

\begin{proof}[Proof of Proposition~\ref{prop:coll}]
By Lemma~\ref{lem:embed} the equal-plane collisions number $O(h)$.
Together with \eqref{eq:18} this gives
\[
 \sum_c\rho(c)^2\ll h^{-2}\left(h+D^{1/2-3\alpha/2+o(1)}\right)
       \ll D^{-1/2+o(1)} .
\]
The denominator is the full $h^2$, even when we retain only part of
the packet. To check uniformity, the arguments used $(M,6Ad_BD)=1$,
the prime factors of $m$ tending to infinity, their distinctness and
the two bounds $P^{2r}\le M\le(2P)^{2r}$. In particular
$2^{\omega(M)}=2^r=\exp(O(\log D/\log P))=D^{o(1)}$ uniformly.
The constants in the real bounds come from $\Omega$ and the fixed
finite set of lattices. This proves the stated uniform form.
\end{proof}

\subsection{Real neighborhoods over finite labels}
\begin{proof}[Proof of Theorem~\ref{th:main}]
First suppose that both tests are centered. It remains to handle
$A>D^{\delta_0}$. Use the primes of Proposition~\ref{prop:haar} for
these two functions. Fix $\varepsilon_0>0$ and choose a compact set
$\Omega\subset Y_K$ such that for all sufficiently large $D$ the
proportion of indices of $H$ discarded in Section~\ref{sec:gram}
is at most $\varepsilon_0$. Indeed take $\Omega$ to contain the
support of a smooth function between zero and one of $\mu_K$-integral
greater than $1-\varepsilon_0/3$, and apply Corollary~\ref{cor:small}
to both coarse marginals. Uniform projection from $H_U$ to $H$
gives the same bound for the refined indices. Fix the compact real
lifts $W$ as in Section~\ref{sec:gram}.

For each retained $t\in H$, use its chosen representative and represent
its lifts in $H_U$ by $tu$ with $u\in\widehat{\cR}^{\,\times}$.
Both finite factors $k_t,l_t$ are then multiplied on the right by
$g_f^{-1}ug_f$, an element of $K^{[r]}$. The real representatives
stay the same. Thus every refined index above $t$ has the same coarse
label $D_t$, even if the value of $C_r$ changes. In either coordinate
the actual finite factor gives a refined coset modulo $U^{[r]}$
inside its coset modulo $K^{[r]}$.

Fix $0<\tau<1$ and write $\mathcal B_\tau$ for the coarse labels
of retained indices for which at least one refined index has
$|C_r|>\tau$. Choose one such witness per label, using its actual
finite cosets modulo $U^{[r]}$. We claim
\[
 \#\mathcal B_\tau\,[K:U^{[r]}]^{-2}
 \ll_{B,W,F,\tau}\mu^2\{|C_r|>\tau/2\}.
\]
Here a label contains two finite coordinates. The claim does not
identify the labels with connected components of the fine quotient.

To prove it, work before division by $G(\Q)$ and take the product
of the two chosen finite cosets, with their respective left factors
$h_i,h_j$. In the two real groups choose balls in a fixed left
invariant metric about the two witness representatives in $W$.
The real derivatives along $x\mapsto x\exp(tX)$ are bounded uniformly
in $D$ because the finite translates commute with these paths and
the original tests have bounded derivatives. Thus one fixed radius
depending on $F,\tau$ makes $|C_r|>\tau/2$ on every resulting box.
Each box has Haar volume comparable to $[K:U^{[r]}]^{-2}$.
Distinct labels yield disjoint boxes before division, by the
definition of $D_t$. All boxes lie in a single compact set independent
of the level, since the finite factors lie in the fixed finite union
of $h_i K$ and the real factors in a fixed enlargement of $W$.
A compact set in $G(\A)^2$ maps to $\XX^2$ with bounded multiplicity because
two lifts differ by a rational pair in the product of that compact
set with its inverse, and the rational subgroup is discrete and closed.
Integration on the quotient proves the claim.

Apply \eqref{eq:I} at threshold $\tau/2$ and use \eqref{eq:5}. Since
$[K:U^{[r]}]=[K:U][U:U^{[r]}]$, this gives
\[
 \begin{aligned}
 \#\mathcal B_\tau
 &\ll_{B,W,F,\tau}[K:U]^2[U:U^{[r]}]^2
    \,\mu^2\{|C_r|>\tau/2\}\\
 &\ll_{B,U,W,F,\tau,\epsilon}
 M^{2+o(1)}M^{-1+\epsilon}=M^{1+\epsilon+o(1)} .
 \end{aligned}
\]
The weight above any one coarse index is exactly $1/h$ because
$H_U\to H$ has equal fibers. Consequently the total weight of
retained lifts over bad labels is at most
\[
 \sum_{c\in\mathcal B_\tau}\frac{N_c}{h}
 \le(\#\mathcal B_\tau)^{1/2}
     \left(\sum_c\rho(c)^2\right)^{1/2}.
\]
The primes were selected in Section~\ref{sec:mom} for the two tests.
Proposition~\ref{prop:coll} holds for every such list and hence
applies to this particular one without further selection.
Use $|C_r|\le1$ on the discarded part and on the bad labels. On all
other lifts the bound is $\tau$. By \eqref{eq:4} and \eqref{eq:II},
\[
 \begin{aligned}
 |\nu_s(F_1\otimes F_2)|
 &\le\varepsilon_0+\tau+
      \left(\#\mathcal B_\tau\sum_c\rho(c)^2\right)^{1/2}\\
 &\le\varepsilon_0+\tau+
 O_{B,U,W,F,\tau,\epsilon}
 \left(D^{-\alpha/2+\epsilon(1/4-\alpha/2)+o(1)}\right).
 \end{aligned}
\]
In the last line the exponent is
\[
 \frac12\left((1+\epsilon)(1/2-\alpha)-1/2\right)
 =-\alpha/2+\epsilon(1/4-\alpha/2).
\]
Taking $\epsilon=\gamma$ and using $\alpha\ge\gamma$ bounds it by
$-\gamma/4$ before the $o(1)$ term. First take the limsup in $D$ with $W,\tau$ fixed,
then let $\varepsilon_0,\tau$ decrease to zero. This proves decay
for two centered tests.

For general smooth compactly supported factors subtract their norm
class means. These means are finite linear combinations of characters.
The two mixed terms tend to zero by Corollary~\ref{cor:small}.
Indeed if $F$ is centered and $\psi$ is a norm character, the
integral with $\psi$ in the second place is $\psi(s)\nu(F\psi)$.
The test $F\psi$ is still centered. For the two means write
$F_{i,0}(x)=\mu_{U,c_U(x)}(F_i)$. Their contribution is exactly
\[
 \begin{aligned}
 \nu_s^U(F_{1,0}\otimes F_{2,0})
 &=\int_{[T]}\mu_{U,c_U(tg)}(F_1)\,\mu_{U,c_U(tsg)}(F_2)\,dt^1\\
 &=\sum_{a,b}\omega_s(a,b)\,\mu_{U,a}(F_1)\mu_{U,b}(F_2).
 \end{aligned}
\]
This proves the assertion for products. Finite sums of smooth
compactly supported products approximate every continuous compactly
supported function uniformly. Finally the measures in the assertion
are uniformly tight along any sequence in question. For the packet
this follows from the coarse marginals and the proper finite
projection $Y_U\to Y_K$. For the comparison measures it follows
from finiteness of the norm classes. Given $\epsilon>0$, choose a compact set
$C\subset Y_U$ so that each marginal of either measure gives its
complement mass at most $\epsilon$ for all large $D$. For a cutoff
$0\le\phi\le1$ equal to one on $C$ with compact support, the integral
of $F-(\phi\otimes\phi)F$ against either measure has absolute value
at most $2\epsilon\|F\|_\infty$. Apply the compactly supported case
to $(\phi\otimes\phi)F$ and let $\epsilon$ tend to zero. This
completes the proof for bounded continuous functions.
\end{proof}

\appendix
\section{Three local examples}\label{app:local}
The following examples concern the algebra of the congruences. No realization by a
global packet is required.

\begin{example}[Deleting a column]
For the Euclidean norm take $U_1=(1,1,9,0)$, $U_2=(2,-11,1,0)$ and negate the third
coordinate of each to obtain $V_1,V_2$. Then $S=\operatorname{diag}(83,126)$ and
\[
 \HH=\begin{pmatrix}
 166&0&-158&-36\\0&252&-36&248\\
 -158&-36&166&0\\-36&248&0&252
 \end{pmatrix}
\]
has rank three. Its leading minor of size three is $438048$, and all
four vectors have zero fourth coordinate. For the leading block the
matrix of minors in the order $12,13,23$ is
\[
 72\begin{pmatrix}581&-83&553\\-83&36&-79\\553&-79&563\end{pmatrix}.
\]
Since $\gcd(83,36)=1$ the gcd is $72$. On the other hand $\HH/2$
has rank one modulo two, so all minors of size two of $\HH$ are
divisible by eight. The minor with rows $1,2$ and columns $1,4$ equals
$166\cdot248=41168$, and $\gcd(72,41168)=8$. This gives $g_2=8$.
Using $72$ would give $d=6$ and $n=9$, requiring
$248\equiv\pm252\bmod9$, which fails for both signs.
\end{example}

\begin{example}[The factor at two]
Take $b\in\Z_2^\times$ with $b^2=-3/13$, possible since $-3/13\equiv1\bmod8$. In
$\Mat_2(\Z_2)$ with the determinant form take
\[
 U_1=\sm{13}001,\quad U_2=\sm01{-48}0,\quad
 V_1=\sm5b{48b}{5/13},\quad V_2=U_2.
\]
The reductions of $U_1,U_2$ are $1_2,E_{12}$ and those of $V_1,V_2$
are $1_2+E_{12},E_{12}$. The planes differ over $\Q_2$ because
the two off-diagonal entries of $V_1$ have ratio $48$ from lower to upper,
whereas all matrices in the first plane satisfy the relation that the lower entry is $-48$ times the upper one.
For the pairing of matrices with entries $(a,b',c,d)$ and
$(A,B',C,D')$ in row order, twice the pairing is
$aD'+dA-b'C-cB'$. Thus
\[
 \det V_1=25/13-48b^2=13,\quad
 2\langle U_1,V_1\rangle=13(5/13)+5=10,\quad
 2\langle U_2,V_1\rangle=-48b+48b=0 .
\]
It follows that $S=\operatorname{diag}(13,48)$ and
$X=\operatorname{diag}(5,48)$. Ordering the columns as $1,3,2,4$
turns $\HH$ into two blocks
$\left(\begin{smallmatrix}26&10\\10&26\end{smallmatrix}\right)$ and
$\left(\begin{smallmatrix}96&96\\96&96\end{smallmatrix}\right)$.
Hence $g_2=\gcd(576,26\cdot96,10\cdot96)=192=2^6\cdot3$,
so $d=8$. Here
\[
 2x_1=10\equiv26\bmod16,\qquad 10\not\equiv\pm26\bmod32.
\]
Thus the exponent $2v_2(d)-2$ in \eqref{eq:C} cannot in general be increased by one.
\end{example}

\begin{example}[Opposite signs]
Take the rank three data $S=\operatorname{diag}(9,250)$ and
$X=\operatorname{diag}(9,-25)$. The same permutation gives a rank one
block with all entries $18$ and a rank two block with diagonal $500$
and off-diagonal $-50$. Thus
\[
 g_2=\gcd(500^2-50^2,18\cdot500,18\cdot50)=900,
 \qquad d=30,\quad n=900/4=225.
\]
Comparing
$2x_4=-50$ with $2C=500$ forces the negative sign modulo nine. The equality
$2x_1=2A=18$ forces the positive sign modulo $25$. Neither single sign works modulo
$225$. In the proof of Lemma~\ref{lem:weight} the two products are
$0$ and $36\cdot550=88\cdot225$, respectively.
\end{example}

\section*{AI USE DECLARATION}
The author used OpenAI's ChatGPT as a tutor when studying new
mathematical concepts and background theory.

ChatGPT contributed to two ideas in the proof. The first was to use
the quasi-Riemann hypothesis \cite{Z} to obtain split primes. The
second, in Section~\ref{sec:mom}, was to choose the signs separately
for each pairing while selecting at each step a single prime for
which the required estimates hold simultaneously for all pairings.

The author also used ChatGPT in formulating the result in terms of
norm classes, deriving the local period estimates, working out the
high-moment induction, and proving the collision estimates, including
those for the indefinite case. ChatGPT also helped the author prepare
the examples, check calculations and references, and draft and
revise the manuscript in English.

The author takes full responsibility for all mathematical arguments
and citations in this paper.

\end{document}